\documentclass[11pt]{amsart}
\usepackage[letterpaper,margin=1in]{geometry}
\usepackage{amsmath,amsfonts,amssymb,amsthm,mathtools}
\usepackage{cases}
\usepackage{hyperref}
\hypersetup{colorlinks=true,citecolor=blue!70!black,linkcolor=red!80!black,linktocpage=true}
\usepackage[capitalise,nameinlink]{cleveref}
\crefname{enumi}{part}{parts}
\usepackage{enumitem}
\usepackage{url}
\usepackage[all]{xy}
\usepackage{tikz-cd}
\usepackage{array} 
\usepackage{mathtools}
\usepackage{faktor}
\usepackage{caption}
\usepackage{verbatim,eucal}
\usepackage{xfrac}

\crefname{paragraph}{observation}{observations}
\Crefname{paragraph}{Observation}{Observations}

\makeatother 

\numberwithin{equation}{section}
\usepackage{aliascnt}
\newcommand{\sharedtheorem}[2]{%
  \newaliascnt{#1}{equation}%
  \newtheorem{#1}[#1]{#2}%
  \aliascntresetthe{#1}%
  \crefname{#1}{#2}{#2s}\Crefname{#1}{#2}{#2s}}
\sharedtheorem{thm}{Theorem}
\sharedtheorem{conjecture}{Conjecture}
\sharedtheorem{theorem}{Theorem}
\sharedtheorem{prop}{Proposition}
\sharedtheorem{proposition}{Proposition}
\sharedtheorem{lemma}{Lemma}
\sharedtheorem{cor}{Corollary}
\sharedtheorem{corollary}{Corollary}
\sharedtheorem{example}{Example}
\sharedtheorem{remark}{Remark}
\sharedtheorem{definition}{Definition}
\sharedtheorem{defns}{Definitions}
\sharedtheorem{conj}{Conjecture}
\sharedtheorem{claim}{Claim}

\newcommand{\philb}{\mathsf{t}}
\newcommand{\zhilb}{\mathsf{z}}
\newcommand{\shilb}{\mathsf{s}}

\newcommand{\qqq}{q}

\newcommand{\ts}{\hspace{.1ex}}
\newcommand{\curlywedgeup}{
\raisebox{.25ex}{\scalebox{.5}{ $\!\!\!\curlywedge$}}}
\newcommand{\bigcurlywedge}{\text{\huge $\curlywedge$}}

\newcommand{\Wedge}{\wedge}
\newcommand{\cross}{\times}

\newcommand{\volv}{\textnormal{vol}_V}
\newcommand{\volx}{\textnormal{vol}_{V^*}}
\newcommand{\coef}{\textnormal{Coef}}
\newcommand{\Hilb}{\textnormal{Hilb}}
\newcommand{\FF}{\mathbb{F}}
\newcommand{\SL}{\text{SL}}
\newcommand{\GL}{\text{GL}}

\newcommand{\mfrac}[3][.85]{\scalebox{#1}{${\displaystyle\frac{#2}{#3}}$}}
\newcommand{\A}{\mathcal A}
\newcommand{\B}{\mathcal B}
\newcommand{\F}{\mathcal F}

\newcommand{\Kirk}{\textnormal{HKirk}}
\newcommand{\Cat}{\textnormal{HCat}}

\newcommand{\ep}{\varepsilon}
\newcommand{\om}{\omega}
\newcommand{\ot}{\otimes}
\newcommand{\del}{\partial}
\newcommand{\ZZ}{\mathbb{Z}}
\newcommand{\CC}{\mathbb{C}}

\DeclareMathOperator{\characteristic}{char}

\newcommand{\detv}{\textnormal{det}_V}
\newcommand{\codim}{\textnormal{codim}}

\begin{document}

\begin{abstract}
We consider reflection groups over arbitrary fields whose exponents and coexponents
are dual with respect to the degree of the discriminant.
These analogs of well-generated complex reflection groups
include 
$\SL_n(\FF_q)$, 
$\GL_n(\FF_q)$,
and all groups in between.
We consider the space
of invariant mixed differential
derivation forms as a module
over the ring of invariant polynomials.
Their Hilbert series often give
Catalan and Kirkman numbers
in the classical setting over $\mathbb{R}$ and $\CC$.
We use the group's duality to show freeness
and provide an explicit basis in terms of 
a basis of invariant derivations
and then give the Hilbert series.
Special cases of our results generalize the descriptions of 
invariant differential forms and derivation forms (multi-derivations) by M\`ui and Crabb.
\end{abstract}

\title{Discriminant-duality reflection groups}


\author{D.\ Hanson}
\address{Department of Mathematics, Jacksonville University,
Jacksonville, Florida 32211, USA}
\email{dhanson3@ju.edu}
\author{A.\! V.\ Shepler}
\address{Department of Mathematics, University of North Texas,
Denton, Texas 76203, USA}
\email{ashepler@unt.edu}

\date{December 16, 2026.\ \ The second author was partially supported by Simons Foundation grant 949953.}
\maketitle

\section{Introduction}

A remarkable tapestry of numerology runs through the invariant theory of complex reflection groups, tracing back to Weyl and Coxeter groups with connections to Lie algebras.
The theory is more complicated over
arbitrary fields, as not all reflections
are diagonalizable.
When a finite group $G\subset \GL(V)$ acts on a finite-dimensional
vector space $V=\FF^n$, there is an induced
action by automorphisms on the polynomial
ring $S=S(V^*)$, as well as on the algebras
of differential forms and derivation forms
(also known as multi-derivations).
Recall that one direction
of the Chevalley, Shephard--Todd Theorem
may fail in the modular setting, i.e., when $\characteristic\FF$ divides $|G|$,
although Serre's Theorem
guarantees that $G$ is
a reflection group whenever
$S^G$ is a polynomial ring.
Notably,
the conclusion of
Solomon's Theorem may fail even in that case:
$S^G$ may be $\FF[f_1, \ldots, f_n]$
for some polynomials
$f_1, \ldots, f_n$, but
$df_1,\ldots,df_n$ need not generate 
the space of invariant differential $1$-forms,
let alone the entire algebra of invariant differential 
forms. See 
Shephard--Todd~\cite{ShephardTodd},
Solomon~\cite{Solomon},
Smith~\cite{SmithBook},
Hartmann~\cite{Hartmann},
and \cite{HartmannShepler}.

The differential forms 
and derivation forms invariant under
the canonical actions of
$\SL_n(\FF_q)$ and 
$\GL_n(\FF_q)$ have been studied extensively in the Dickson--M\`ui literature.
See Dickson~\cite{Dickson1911},
M\`ui~\cite{Mui1975},
Crabb~\cite{Crabb2005},
Kameko and Mimura~\cite{KamekoMimura2007}, 
Wan and Wang~\cite{WanWang2011},
and Ou~\cite{Ou2023}, for example.
These are the invariants of the $\FF$-algebras
$S(V^*)\otimes \wedge V^*$
and
$S(V^*)\otimes \wedge V$, respectively.
Here we instead consider the invariants 
in the algebra $S(V^*)\ot \wedge V^* \ot \Wedge V$
of mixed differential derivation forms,
or simply {\em mixed forms}.
When $G$ is a coincidental Coxeter or complex reflection group, Reiner, Sommers, and the second author~\cite{ReinerSheplerSommers}
connect these invariants
to Kirkman numbers
and obtain combinatorial descriptions.
We explore
these invariants from the wider viewpoint of
{\em duality reflection groups}.

Irreducible Coxeter and well-generated complex
reflection groups are well known to satisfy
a duality in their exponents and coexponents, see~Orlik and Solomon~\cite{OrlikSolomon1980}.
The spaces
of invariant differential
$1$-forms and invariant
derivations are both free modules
over the ring of invariants $S^G$,
with
the exponents and coexponents recording the degrees 
of elements in a
 homogeneous basis of each.
 The exponents and coexponents add in pairs to the 
{\em Coxeter number}
of the group.

We extend these notions from the classical setting of complex reflection groups
to the modular setting
by defining an analog of the Coxeter number $h(G)$ in \cref{CoxeterNumberDef}
in terms of the invariant theory
of differential $1$-forms and derivations.
When the
exponents and coexponents of the group add in pairs
specifically
to the degree of the discriminant polynomial,
we call the group {\em discriminant-duality},
see \cref{DiscriminantPolynomial,DiscriminantDualityDefinition}.
Such groups always contain transvections when $n>1$, 
see \cref{DiscriminantDualityIsNotCoxeter},
and include nontrivial $\SL_n(\FF_q)$, 
$\GL_n(\FF_q)$,
and all groups in between,
for any finite field $\FF_q$.
In fact, we argue that
discriminant-duality groups provide the natural analog of irreducible Coxeter and well-generated complex reflection groups in the modular setting. 
Indeed, every modular duality group 
that we have examined
either satisfies discriminant-duality or else just
arises from a duality reflection group
over $\mathbb{R}$ or $\CC$.

Recent work of Rhoades and Wilson \cite{RhoadesWilson2026}
determines the Hilbert series and inverse systems of
superspace coinvariant algebras for $\SL_n(\FF_q)$, 
$\GL_n(\FF_q)$,
and all groups in between.
Although these coinvariant algebras differ from the invariant
mixed forms considered here, their Hilbert series involve
the same exponent--coexponent duality, and their modular
higher Euler operators are closely related to the basic
invariant derivations used here, see \cref{GL}.

Broer and Chuai~\cite{BroerChuai} used ramification of primes
to develop a Jacobian criterion
for determining the freeness of an invariant space
$(S\ot M)^G$ for any $\FF G$-module $M$
as an $S^G$-module
in terms of local data at each reflecting
hyperplane of a finite group $G$.
We use this approach for a discriminant-duality group $G$
to show that $(S\ot\wedge V^*\ot \wedge V)^G$
is free,
assuming $\characteristic \FF \neq 2$,
and
construct an explicit basis arising solely from a set of basic derivations, 
see \cref{isfree,particularbasis}.
We also
compute its Hilbert series,
see 
\cref{HilbertSeries}:


\vspace{0.5ex}

\begin{theorem}
\label{IntroductionHilbertSeries}
Let $G\subset \GL(V)$
be a discriminant-duality group,
e.g., $1\neq \SL_n(\FF_q)\subset G \subset \GL_n(\FF_q)$.
The algebra of invariant mixed forms,
$(S\ot \wedge V^*\ot \wedge V)^G$, is a trigraded
free $S^G$-module.
Its Hilbert series 
is
the product of $\Hilb(S^G,\philb)$ 
and
$$
f:=\Big(\philb^{h}\,
\prod_{i=1}^n(1+\philb^{-m_i^*}\zhilb)
\
+
\mfrac{1-\philb^{h}}{1- \zhilb\, \shilb}
\ 
\Big)\prod_{i=1}^n
(1+ \philb^{m_i^*}\, \shilb)
-
\mfrac{(\zhilb\, \shilb)^{n+1}
\, (1-\philb^{h})}{1- \zhilb\, \shilb}
\prod_{i=1}^n
(1 + \philb^{m_i^*}\zhilb^{-1})
$$
if $G$ contains a diagonalizable reflection,
and otherwise is $\Hilb(S^G,\philb)\, (f+(1-\philb^h)\,\shilb^n)$.
\end{theorem}

\vspace{0.5ex}

\noindent 
Here, the coefficient of $\philb^i\,\zhilb^k\,\shilb^r$ in the Hilbert series is the $\FF$-dimension of $(S^i\ot \wedge^k V^*\ot \wedge^r V)^G$,
the analog of the Coxeter number is
$h=e|\A|$
(see \cref{CoxeterNumberDef,DiscriminantDualityDefinition}),
and the coexponents of $G$
are $m_1^*,\ldots,m_n^*$ (see \cref{dualitygroups}).
See \cref{GL} for results applied to $\SL_n(\FF_q)$ and $\GL_n(\FF_q)$ explicitly
and
note that all reflections in $\SL_n(\FF_q)$ are nondiagonalizable.
Motivated by the Hilbert series interpretations of the traditional
$\philb$-Catalan and $\philb$-Kirkman numbers for
complex reflection groups, we define analogous series for discriminant-duality groups
in~\cref{HilbertSeriesSection}.

We express the $S^G$-bases in \cref{isfree,particularbasis}
for any discriminant-duality group $G\subset \GL(V)$ 
in terms of
any set of 
basic derivations $\theta_1,\ldots,\theta_n$
and
a set of basic $1$-forms 
$\omega_1,\ldots,\omega_n$
constructed through dualizing, see \cref{Dual1-Forms}.
%
We also use a generalization $d\theta_E^{(k)}$
of the exterior derivative of the Euler derivation, see 
\cref{dthetaeK}.
We obtain explicit graded isomorphisms
of $S^G$-modules in \cref{SplitAsTensor},
providing the decompositions 
$$
(S\ot\wedge^k V^*\ot\wedge^r V)^G
\ \cong\ 
    (S\ot\wedge^k V^*)^G\ \ot_{S^G}\ (S\ot\wedge^r V)^G 
\qquad
\text{ when } k>r
\, .
$$

\noindent Special cases 
arise,
see \cref{twistedwedging,DerivationForms}:

\begin{itemize}[leftmargin=4ex]
    \item 
    The space of invariant differential forms is a free exterior algebra under a twisted wedge product,
    as observed in \cite{HartmannShepler}: 
$$
\  \qquad \ \
(S\ot \wedge V^*)^G
=
\bigcurlywedge_{S^G}\{\omega_1,\ldots,\omega_n\}
=
S^G\text{-span}\{\omega_{i_1}\curlywedge\cdots\curlywedge\omega_{i_k}:1\leq i_1<\cdots<i_k\leq n\}\, .
$$

\item
The space 
of invariant derivation forms is a free exterior algebra (under the usual wedge product) exactly when $G$ contains a diagonalizable reflection: 
$$
\ \ (S\ot\wedge V)^G
\ = 
\begin{cases}
    \bigwedge_{S^G}\{\theta_1, \ldots, \theta_n\}
&\text{when }G\text{ has a diagonalizable reflection,}\\
\rule{0ex}{3ex}
S^G\, \volv
\ \oplus\ 
\bigoplus\limits_{0\leq r < n}
 \bigwedge^r\nolimits_{S^G}
 \{\theta_1,\ldots, \theta_n\}
&\text{otherwise.}
\end{cases} 
$$
\end{itemize}

\vspace{1ex}

\noindent In particular, if any reflection of $G$ is diagonalizable,
$$
(S\ot\Wedge V)^G
\ \cong\
S^G \ot\Wedge V
\qquad\text{ as $\FF$-algebras}
\, ,
$$
extending results of Crabb~\cite{Crabb2005}
on groups containing $\SL_n(\FF_q)$.

\vspace{2ex}

\subsection*{Outline}
In \cref{background}, we establish notation for 
reflection groups, hyperplane arrangements, and mixed differential derivation forms.
We define an analog of the Coxeter number
for indecomposable reflection groups whose invariant $1$-forms and derivations are free
and introduce discriminant-duality groups in
\cref{dualitygroups}.
Discriminant-duality groups acting over fields of characteristic $\neq 2$
are the focus of Sections \ref{DivisabilityLemmaSection}--\ref{GL}.
\cref{DivisabilityLemmaSection}
establishes some technical lemmas regarding divisibility,
and \cref{InvariantTheorySection} recalls the
twisted wedge product and duality between basic $1$-forms and basic derivations.  In \cref{InvariantTheorySection}, 
we also
determine the structure of the space of invariant mixed forms of fixed exterior ranks.
We describe the algebra of all invariant mixed forms
in \cref{ExplicitBasisSection},
as well as the algebra of invariant derivation forms.
Hilbert series are
given in \cref{HilbertSeriesSection},
yielding
series related to Catalan and Kirkman numbers
in the classical setting.
Finally, in \cref{GL}, we apply these results to $\SL_n(\FF_q)$, $\GL_n(\FF_q)$, and all groups in between.

\vspace{2ex}

\subsection*{Notation}
Throughout, we fix 
a finite-dimensional vector space $V=\FF^n$ over a field $\FF$ of arbitrary characteristic.
Starting in
\cref{DivisabilityLemmaSection},
we assume
$\characteristic\FF\neq 2$.
We identify the symmetric algebra
$S:=S(V^*)$ with the polynomial ring $\FF[V]=\FF[x_1,\ldots,x_n]$ 
for an $\FF$-basis $x_1,\ldots,x_n$ of $V^*$ 
and denote its field of fractions by
$\F(S)$.
For a finite group $G\subset \GL(V)$,
we take the
natural dual action on $V^*$
(given by $gf=f\circ g^{-1}$
for $g$ in $G$, $f$ in $V^*$)
and extend as usual to an action on $S$ by 
automorphisms.
All tensor products are over $\FF$ unless
otherwise indicated, and 
we extend the action of $G$ on vector spaces $A$ and $B$ to an action on the tensor product $A\ot B$
diagonally, i.e., $g(a\ot b)= g(a)\ot g(b)$.
For any $\FF G$-module $M$, we write
$M^G$ for the space of invariants.
The set of all subsets of $[n]=\{1,\ldots,n\}$ with $k$ elements is denoted by $\tbinom{[n]}{k}$.
We set $\tbinom{[n]}{k}=\varnothing$
and $\tbinom{n}{k}=0$
for $k>n$ or $k<0$.
We use the notation $\doteq$ to indicate
equality up to a nonzero scalar
in $\FF$.

\vspace{2ex}

\section{Reflection Groups and Mixed Forms}
\label{background}

We establish some notation for reflection
groups and mixed differential derivation forms
before turning to duality groups in the next section.

\vspace{2ex}

\subsection*{Hyperplane arrangements and reflection groups}
Recall that $g\neq \text{Id}$ in $\GL(V)$ is a {\em reflection} about a hyperplane $H$ in $V$
if $g$ fixes $H$ pointwise.
We call 
$H=V^g=\{ v\in V: gv=v\}$
the 
{\em reflecting hyperplane}
of $g$
and $V_g=\text{Im}(g-\text{Id})$
its {\em root line}.
We fix a linear form $\ell_H$ in $V^*$ 
with $H=\ker \ell_H$, 
which is unique up to a nonzero scalar.
The root line of a reflection $g$ is then spanned by the
{\em root vector}  $\alpha_g$ in $V$
which satisfies
$$g(v)=v+\ell_H(v)\,\alpha_g
\quad\text{ for all }
v\in V\, .
$$ 
Reflections come in two flavors:
\vspace{0.5ex}
\begin{itemize}
    \item 
a reflection $g$ is diagonalizable\hspace{4.5ex}$\iff$ $\det(g)\neq 1$ 
$\iff$ $V_g\cap V^g=\{0_V\}$
$\iff$ $\alpha_g\notin H$,
\item
a reflection $g$ is nondiagonalizable $\iff$ $\det(g)=1$ 
$\iff$ $V_g\subset V^g$ \hspace{6.8ex}
$\iff$ $\alpha_g\in H$.
\end{itemize}
\vspace{0.5ex}
A nondiagonalizable reflection is called a {\em transvection}.

Let $G\subset \GL(V)$ be a 
 {\em reflection group}, i.e., a 
group
generated by reflections.
We assume all reflection groups
are finite and nontrivial.
Set
$$
e=e(G)= \text{the maximal order of a diagonalizable reflection in $G$}
$$
with $e=1$ when $G$ contains no diagonalizable
reflections.
Note that the case $e=n=1$ cannot arise
as $G$ is nontrivial.
A hyperplane $H$ in $V$ is a \textit{reflecting hyperplane of $G$}
if $G$ contains a reflection about $H$.
The {\em hyperplane arrangement}
$\A=\A(G)$ is the 
set of the reflecting hyperplanes of $G$.
The defining polynomial $Q$, defined up to a nonzero scalar, of $\A$ is 
$$
Q
=\prod_{H\in\A}\ell_H\,.
$$

\subsection*{Pointwise stabilizers
of reflecting hyperplanes}
The pointwise stabilizer subgroups
$G_H=\{g\in G: g \text{ fixes $H$ pointwise} \}$
for the reflecting hyperplanes
$H$ in $\A$
play an important role in invariant theory. 
The transvections in $G_H$ generate
a normal subgroup \text{$K_H$ of $G_H$:}
$$
K_H
=\langle\,\text{transvections in $G_H$}\,\rangle
=\ker(\,\det:G_H\to \FF^\times\,)\, .
$$
We set 
$$e_H=e(G_H)=[G_H:K_H]
\ =\ \frac{1+\#\{\text{reflections in $G$ about $H$}\}}
{1+\#\{\text{nondiagonalizable reflections in $G$ about $H$}\}}
\, 
$$
and note that $G_H=K_H\rtimes \ZZ/e_H\ts\ZZ$.

\vspace{1.5ex}

\subsection*{Maximal transvection root space}
For any Coxeter group or complex reflection group,
the root line of a reflection is perpendicular
to the reflecting hyperplane with respect to some 
invariant inner product.
Over fields of positive characteristic, $G$ may contain transvections,
whose root lines
lie in the reflecting hyperplane.
The {\em transvection root space} for $H$ in $\A$
is the subspace of $H$ spanned by
the root lines $V_g$ for $g$ a transvection about $H$.  We set
$$
\begin{aligned}
b_H\
&=\ \dim_{\FF}(\text{transvection root space for } H)
\, ,
\end{aligned}
$$
i.e., $b_H$ is the dimension of 
the span of the root vectors
of transvections in $G$ about $H$.
We say the transvection root space for $H$
is {\em maximal} when it spans all of $H$, i.e.,
$b_H=n-1$.
This is the case for any hyperplane $H$ in $V=\FF_q^n$ when $\SL_n(\FF_q)\subset G\subset \GL_n(\FF_q)$ for any finite field $\FF_q$.

\vspace{1.5ex}

\subsection*{Pre-ordained degree}
For any $\FF G$-module $M$,
the space $S\ot M$ is graded by polynomial
degree in the first tensor component,
$S\ot M = \bigoplus_{i\geq 0}\, S^i\ot M$,
and we say the elements of $S^i\ot M$
are homogeneous of (polynomial) degree $i$.
Here, we are using
the natural grading on 
the polynomial ring $S(V^*)= 
S=\bigoplus_{i\geq 0} S^i$
with $S^i$ the $\FF$-vector space spanned by
the homogeneous polynomials of degree $i$
for $V^*$ in degree $1$.
We are interested in the structure of the invariants $(S\ot M)^G$ as a module over the ring 
of invariant polynomials 
$S^G$
acting by multiplication
in the first tensor component.
For a fixed $\FF G$-module $M$
with $d=\dim_{\FF}(M)$ for which $(S\ot M)^G$ is free over $S^G$, say with homogeneous basis $\eta_1, \ldots, \eta_d$,
we define
$$
\Delta_{G}(M) 
= \sum_{i=1}^d \deg \eta_i\,.
$$
Note that $\Delta_{G}(M)$ does
not depend on the choice of basis
by the graded Nakayama lemma
(see~\cite[Proposition~A.20]{OrlikTerao},
\cite[Corollary~5.2.5]{SmithBook},
\cite[Section~2.10]{CampbellWehlau}).
When a finite group $G=G_H$
fixes pointwise a single reflecting hyperplane
$H$ in $V$, the $S^{G_H}$-module
$(S\ot M)^{G_H}$
is always free
(see, e.g.,~\cite[Proposition~6]{BroerChuai}),
so
$\Delta_{G_H}(M)$ is well-defined in this special case.

\vspace{1.5ex}

\subsection*{Local to global (Jacobian criterion)}
We recall a criterion 
by Broer and Chuai~\cite[Theorem~3]{BroerChuai}
which uses local data at each reflecting hyperplane of $G$
to determine the global data $\Delta_G(M)$.
For an arbitrary finite group $G$
and $\FF G$-module $M$ with $d=\dim_\FF(M)$,
a set of homogeneous
$\F(S)$-independent elements
$\eta_1, \ldots, \eta_d$ in 
$(S\ot M)^G$ 
is an $S^G$-basis
for $(S\ot M)^G$ 
exactly
when their
degrees
sum to the necessary pre-ordained
degree governed by the pointwise stabilizers $G_H$ for $H\in\A$: 
\begin{equation}
\label{BroerChuai}
\eta_1,\ldots,\eta_d\text{ are an }
S^G\text{-basis of }
(S\ot M)^G\ \ 
\text{ if and only if }
\ \ 
\sum_{i=1}^d \deg\eta_i
=
\sum_{H\in \A} \Delta_{G_H}(M)
\, .
\end{equation}
In other words,
one need only check 
the degree of the (nonzero) determinant
of the coefficient matrix
$\coef(\eta_1,\ldots, \eta_d)$
with respect to some $\FF$-basis of $M$.
This implies

\begin{equation}
\label{SumOfDeltas}
\Delta_G(M)=\sum_{H\in\mathcal{A}}\Delta_{G_H}(M)
\qquad\text{whenever }
(S\ot M)^G \text{ is a free }S^G\text{-module}\, .
\end{equation}
This is an analog of Solomon's original (Jacobian) criterion 
for
finding an $S^G$-basis of $(S\ot V)^G$ 
and $(S\ot V^*)^G$
adapted to the setting
when $\characteristic\FF>0$,
see~\cite[Proposition~6.47, Corollary~6.61]{OrlikTerao}
and~\cite{HartmannShepler}.
This reduction from global to local data was 
developed further by
Gutkin~\cite{Gutkin} and later Opdam~\cite[Lemma 2.1]{Opdam}
working over $\CC$,
also see~\cite[\S 4.5.2]{Broue},~\cite[Chapter 10, Section 2]{LehrerTaylor},
and~\cite[Lemma~4.1]{ReinerShepler}.

\vspace{2ex}

\subsection*{Mixed differential derivation forms}
Elements of $S\ot \Wedge V^*$ 
are called {\em differential forms} 
with $S\ot V^*$ the {\em $1$-forms}, and
elements of $S\ot \Wedge V$
are called
{\em derivation forms on $V$}
with $S\ot V$ the {\em derivations}. 
We investigate the action of reflection groups on 
$$S\ot \wedge V^*\ot \wedge V
\ =\ 
\bigoplus_{k=0}^n\bigoplus_{r=0}^n 
\ 
S\ot \wedge^k V^*\ot \wedge^r V\,,
$$ 
the algebra of
{\em mixed differential derivation forms},
or simply {\em mixed forms}.
Note that this algebra is a module over 
both $S\ot \wedge V^*$ and $S\ot \wedge V$ 
through the appropriate embeddings
$S\ot \wedge V^*
\hookrightarrow S\ot \wedge V^*\ot \FF$ 
and $S\ot \wedge V \hookrightarrow
S\ot \FF\ot \wedge V$.
We view all of these as algebras under the usual (unsigned) tensor component-wise multiplication.  We also write $\eta\wedge\eta'$
for the product of $\eta$ and $\eta'$
when both are differential forms
or both are derivation forms
to emphasize the fact that the exterior
parts occur in the same tensor component.

We may write mixed forms explicitly after
fixing an $\FF$-basis $v_1, \ldots, v_n$ of $V$ and
dual basis $x_1, \ldots, x_n$ of $V^*$.
For $I=\{i_1,\ldots, i_k\}$ with $i_1<\cdots< i_k$, we write
$$
\begin{aligned}
x_I=x_{i_1}\wedge\cdots\wedge x_{i_k}
\in \Wedge^k V^*
\qquad\text{ and }\qquad
v_I= v_{i_1}\wedge\cdots\wedge v_{i_k}
\in \Wedge^k V
\end{aligned}
$$
where
$x_I=v_I=1$ in $\FF$ for $I=\varnothing$
and $\volv:=v_I$ and $\volx:=x_I$ for $I=[n]$.
For $\eta_1, \ldots, \eta_d$
in the $S$-module 
$S\ot \wedge^k V^*\ot \Wedge^r V$
of rank $d=\tbinom{n}{k}\tbinom{n}{r}$,
we write $\coef(\eta_1, \ldots, \eta_d)$
for the coefficient matrix
with respect to the standard $\FF$-basis
$$
\{x_I\ot v_J: I\in\tbinom{[n]}{k}, J\in \tbinom{[n]}{r}
\}
$$ of 
$\wedge^k V^*\ot \Wedge^r V$.
Recall that $\tbinom{[n]}{k}$ is
the set of all subsets of $[n]=\{1,\ldots,n\}$ with $k$ elements.

One mixed form which is invariant 
under any linear transformation in $\GL(V)$ 
is the exterior derivative of the Euler derivation
$\theta_E$:
$$
d\theta_E=d(\theta_E)=1\ot x_1\ot v_1+\cdots+1\ot x_n\ot v_n
\quad
\in (S \ot \wedge^1 V^* \ot \wedge^1 V)^G
\, .
$$
We are interested in mixed forms which, like $d\theta_E$, are not products of
an invariant $1$-form in $(S\ot V^*)^G$
and an invariant derivation in $(S\ot V)^G$.
We define a generalization of $d\theta_E$
which is also invariant under any linear transformation in $\GL(V)$:
For $k=0,\ldots,n$, set
\begin{equation}
\label{dthetaeK}
d\theta_E^{(k)}:=\sum_{I\in\tbinom{[n]}{k}}1\ot x_I\ot v_I
\quad
\in (S \ot \wedge^k V^* \ot \wedge^k V)^G\, .
\end{equation}
Notice that $d\theta_E^{(1)}$ is just $d\theta_E$.
Furthermore,
${k!}\ d\theta_E^{(k)}
=(d\theta_E)^k$
so 
$d\theta_E^{(1)}, \ldots, 
d\theta_E^{(n)}$ serve as substitutes
for powers of $d\theta_E$ when 
$0<\characteristic\FF \leq n$.

\section{Duality Groups}
\label{dualitygroups}

We take motivation from the {\em duality} irreducible complex reflection groups, i.e., 
those exhibiting a duality of exponents and coexponents.
These are also precisely the
{\em well-generated} complex reflection groups, i.e., those
 generated by $n=\dim V$ reflections.

For a reflection group $W\subset \GL(V)$, 
one asks if
the $S^W$-modules $(S\ot V^*)^W$ and $(S\ot V)^W$ 
are always free,
particularly
in the case that
$S^W$ is a polynomial algebra.
Note that $S^W$ is not always a polynomial algebra
and that $(S\ot \Wedge V^*)^W$ and $(S\ot \wedge V)^W$ need
not be free even when $(S\ot V^*)^W$ and $(S\ot V)^W$ are free
over $S^W$, see
\cref{NotFree}.
We recall some facts for special cases
(see~\cite{OrlikTerao,BroerChuai,Hartmann,HartmannShepler,HansonShepler2024}):

\vspace{1.5ex}

\begin{itemize}[itemsep=1.5ex]
\item 
When $\characteristic\FF$ does not divide $|W|$,
both $(S\ot V^*)^W$ and $(S\ot V)^W$ 
are free.
\item 
When $S^W$
is a polynomial ring
and $W$
contains no transvections,
then
$(S\ot V^*)^W$  
is free.
\item 
When $W$ fixes a hyperplane pointwise,
both $(S\ot V^*)^W$ and $(S\ot V)^W$ 
are free.
\item
When the transvection root space for every reflecting hyperplane is maximal and $\FF=\FF_p$, a finite field of prime order, 
then both $(S\ot V^*)^W$ and
$(S\ot V)^W$ are free.
\item 
When the transvection root space for every reflecting hyperplane is maximal,
then
$(S\ot V^*)^W$ is free if and only if
$(S\ot V)^W$ is free.
\end{itemize}

\vspace{2ex}

\subsection*{Exponents and coexponents}
We now fix an indecomposable 
reflection group ${G\subset\GL(V)}$ for which 
the space $(S\ot V^*)^G$
of invariant $1$-forms
and the space $(S\ot V)^G$ 
of invariant derivations are both free $S^G$-modules:
\vspace{1.5ex}

\begin{itemize}[itemsep=1.5ex]
    \item
Elements in a homogeneous $S^G$-basis $\om_1,\ldots, \om_n$ of $(S\ot V^*)^G$
are called {\em basic $1$-forms},
and their respective degrees $m_1\leq \cdots \leq m_n$ are the {\em exponents} of $G$.
\item
Elements in a homogeneous $S^G$-basis $\theta_1, \ldots, \theta_n$ of $(S\ot V)^G$
are called {\em basic derivations},
and their respective degrees $m_1^*\geq \cdots \geq m_n^*$ are the {\em coexponents} of $G$.
\end{itemize}
\vspace{1ex}
Note that the exponents and coexponents 
do not depend on the choice of basis.
Also, even when 
$S^G=\FF[f_1,\ldots,f_n]$,
the exterior derivatives
$df_1, \ldots, df_n$ may not generate
$(S\ot V^*)^G$
when $G$ contains transvections
(see Hartmann~\cite{Hartmann}),
so $m_i \neq \deg f_i -1 $ in general.

\vspace{2ex}

\begin{remark}
\label{DeltaEasyCases}
\emph{
The free $S^G$-modules 
$(S\ot V^*)^{G}$ and
$(S\ot V)^{G}$
have bases whose
degrees sum to, respectively,
$$
\Delta_G(V^*)=\sum_{i=1}^n m_i=\sum_{H\in\A}(e_H\,b_H+e_H-1)
\qquad
\text{and}
\qquad
\Delta_G(V)=\sum_{i=1}^n m_i^*=|\mathcal{A}|\, ,
$$
see Hartmann and the second author~\cite{HartmannShepler}, Broer and Chuai~\cite{BroerChuai}, and~\cite[Theorem~3.2]{HansonShepler2024}.
}
\end{remark}
\vspace{2ex}

\subsection*{Analog of Coxeter number}
Recall that for $W$ an irreducible Coxeter or well-generated complex reflection group, 
each $m_i^*\neq 0$, and
the Coxeter number is
$$
h(W)=m_n+1= \max_{1\leq i\leq n}\{m_i+1\}
\, .
$$

\vspace{2ex}

\begin{definition}
\label{CoxeterNumberDef}
{\em
For the indecomposable group $G$, 
we define an analog of the Coxeter number
$$
h(G)=
       m_d +1 
       \qquad \text{for } 
       d=\codim\, V^G\, .
$$
}
\end{definition}

\vspace{2ex}

\begin{remark}
\label{ReformulationCoxeterNumber}
{\em 
This is an appropriate 
analog of the Coxeter number since $V^G$ is often nontrivial
(the indecomposable group may be reducible).
In fact, we may express
$h(G)$ as
$$
h(G)
= 
\max_{ \rule{0ex}{1.5ex}
1\leq i\leq n
}\{m_i+1: m_i^*\neq 0\} 
\, .
$$
\vspace{0.5ex} 

\noindent Indeed, if $v_{d+1}, \ldots, v_{n}$
form an $\FF$-basis of $V^G$,
then $1\ot v_{d+1}, \ldots, 1\ot v_{n}$
are invariant derivations
whose $S^G$-span misses
the Euler derivation
$\theta_E=\sum_{i=1}^n x_i\ot v_i$.
Then, as $G$ is nontrivial,
$$
m_d^*=1
\quad\text{and}\quad
m^*_{d+1}=\cdots= m^*_{n}=0
\, .
$$

\noindent Notice that 
if $G$ is irreducible 
(e.g., $\SL_n(\FF_q)$ or $\GL_n(\FF_q)$), 
then $V^G= \{0_V\}$
and $m_n^*=1\neq 0$. Hence 
$$
h(G)=
    m_n+1 
    \qquad
    \text{when  $G$ is irreducible}
\, .
$$
}
\end{remark}

\vspace{1.5ex}

\begin{remark}
{\em
For $W$ an irreducible Coxeter or 
well-generated complex reflection group,
$$
h(W) = \deg f_n\,,
$$ where
$S^W=\FF[f_1, \ldots, f_n]$ with the $f_i$ homogeneous
of nondecreasing degree.
This is not the case in general;
for example, $h(G)= m_n+1=\deg f_n$
for the reflection group $G=\GL_n(\FF_q)$
but usually not for
$G=\SL_n(\FF_q)$
(see~\cref{GL}).
Note that when \(G\) contains no transvections
and $S^G=\FF[f_1,\ldots, f_n]$ is a polynomial algebra,
the exponents 
always satisfy \(m_i+1=\deg f_i\) for all \(i\),
see Hartmann~\cite{Hartmann}. 
This may fail when $G$ contains transvections.
}
\end{remark}

\vspace{2ex}

\subsection*{Duality groups}
We now extend the notion of duality
to modular reflection groups.

\vspace{2ex} 

\begin{definition}
\emph{
The indecomposable group $G$ is an {\em $h$-duality group} when the exponents and coexponents sum in pairs to a fixed
integer $h>0$, i.e., 
$$
m_i + m_i^*=h 
\quad\text{ for }
1\leq i \leq n
\, .
$$
}
\end{definition}

\vspace{2ex}

The next lemma implies that $h$ is determined.

\vspace{2ex}

\begin{lemma}
\label{hEqualsh(G)}
If $G$ is an $h$-duality group,
then $h$ is the analog of the Coxeter
number:
$$h=h(G)\, . $$
\end{lemma}
\begin{proof}
By \cref{ReformulationCoxeterNumber},
$m_d^*=1$ for $d=\codim\, V^G$,
so
$$
h(G)
= m_d+1
= m_d + m_d^*
= h
\, .
$$
\end{proof}

If $G$ is an $h$-duality group, we 
thus may simply call $G$ a \textit{duality group}, 
and we set $h=h(G)$ henceforth.
Again recall that any irreducible Coxeter or well-generated
complex reflection group $G$
is a duality group,
see~\cite{OrlikTerao}.

\begin{lemma}\label{DualityGiveCoxeterNumber}
If $G$ is a duality group,
then the analog of the Coxeter number
of $G$ is
$$
h
\ =\ 
\tfrac{1}{n}
\sum_{H\in \A} (1+ b_H)\, e_H
\, 
\qquad\text{ in }
\mathbb{N}.
$$
\end{lemma}
\begin{proof}
If the exponents and coexponents
add in pairs to $h$, then \cref{DeltaEasyCases} implies
$$
n\,h = \sum_{i=1}^n  (m_i + m_i^*)
=\sum_{H\in \A} 
(1+ b_H)\, e_H
\, .
$$
\end{proof}

\vspace{2ex}

\begin{remark}
\emph{
\cref{DualityGiveCoxeterNumber} recovers a 
well-known fact in the classical setting.
When $\FF$ is $\mathbb{R}$ or $\CC$,
$b_H=0$ for all $H$ in $\A$,
and $m_n^*=1$ when
the group is irreducible 
(see~\cite[Lemma~9.1]{ReinerShepler}).
Thus for $W$ an irreducible Coxeter or well-generated complex reflection group,
say with $S^W=\FF[f_1,\ldots,f_n]$
for homogeneous basic invariants $f_1, \ldots, f_n$
of nondecreasing degrees,
\vspace{1ex}
$$
h
=
\deg f_n
=
m_n+1
=
\tfrac{1}{n}
\sum_{H\in \A} \, e_H
=
\frac{
\#\,\text{reflections}\ +\
\#\,\text{reflecting hyperplanes}}
{n}
\, .
$$
}
\end{remark}

\vspace{2ex}

\subsection*{Discriminant polynomial}

We consider the
 {\em discriminant polynomial}
 of $G$,
\begin{equation}
\label{DiscriminantPolynomial}
 \delta=\prod_{H\in \A} \ell_H^{\,e_H}
 \qquad\text{ in } S^G
\,,
\end{equation}
for $\ell_H$ in $V^*$ defining the hyperplane $H$
and $e_H=e(G_H)$ the maximal order of a diagonalizable reflection in $G$ about $H$ (with $e_H=1$ when none exist), 
compare with \cite[Definition~6.44]{OrlikTerao}.
For the Weyl group of type $\text{A}_{n}$, 
$$
\delta
\ =
\prod_{1\leq i<j\leq n+1} (x_i-x_j)^2
\, ,
$$ 
the square of the Vandermonde determinant, 
under the projection to $\mathbb{R}^n$.
For a complex reflection group more generally,
$$\delta \doteq Q J$$
for $J=\det\{ \del f_i/\del x_j \}$
where $S^G=\CC[f_1,\ldots, f_n]$.


Over arbitrary fields, 
often
$\delta\not\doteq Q J$ 
even if $S^G=\FF[f_1, \ldots, f_n]$.
Also note that 
$$
\delta\not\doteq Q_{\det} Q_{\det^{-1}}
$$ in general for $Q_{\det}$ and $Q_{\det^{-1}}$
generating the $\det$ and $(\det^{-1})$-invariant
polynomials, respectively, as free modules over $S^G$.
Indeed,
$Q_{\det}Q_{\det^{-1}}
\doteq 1$
when
all the reflections in $G$ are transvections.
Here $\det$ is the linear character
$\detv:G\rightarrow \FF^{\times}$
of $G$ acting on $V$.

\vspace{2ex}

\subsection*{Discriminant-duality groups}

We now single out the duality groups whose exponents and
coexponents add in pairs to the degree of the discriminant polynomial.

\vspace{2ex} 

\begin{definition}
\label{DiscriminantDualityDefinition}
{\em 
We call a duality group $G$ {\em discriminant-duality}
when
$$
h=e|\A|
\, ,
$$
i.e., when its Coxeter number analog is 
the number of reflecting hyperplanes
times the maximal order of a diagonalizable
reflection (or $1$ when none exist).
In this case, $e|\A|=\deg\delta$
by \cref{TFAE-Disc-Duality} below, justifying the name.
}
\end{definition}

\vspace{1ex}

Discriminant-duality groups provide the natural analog of irreducible Coxeter and well-generated complex reflection groups in the modular setting.
Indeed, every duality group 
in the modular setting 
that we have studied
is either discriminant-duality or simply
arises from a duality reflection group
over $\mathbb{R}$ or $\CC$.
Examples of discriminant-duality groups include $\SL_n(\FF_q)$, $\GL_n(\FF_q)$, and all groups in between (see \cref{GL}), 
as well as pointwise stabilizers in those groups of 
proper subspaces of $V=\FF_q^n$,
for any finite field $\FF_q$.
Note that if the indecomposable group $G$ fixes a single hyperplane $H$ in $V$ pointwise,
then
the transvection root space for $H$ must be maximal (see \cite[Section~2.8]{HansonShepler2024})
so $G$ is a discriminant-duality group with $h=e$,
see~\cref{OneHyperplane}.

\vspace{2ex}

\begin{lemma}
\label{TFAE-Disc-Duality}
The following are equivalent:
\vspace{.5ex}
\begin{enumerate}[itemsep=1ex]
    \item\label{B} $G$ is a  discriminant-duality group.
    \item\label{C}
   $G$ is a duality group
   with
   $h=\deg\delta=\sum_{H\in\A}e_H$.
\item\label{D}
The transvection root space for each reflecting hyperplane $H$ in $\A$ is maximal.
  \end{enumerate}
  
  \vspace{1ex}
  
\noindent When these conditions hold, $G$ acts transitively on $\A$, and $e_H=e$ for all $H$ in $\A$.
\end{lemma}
\begin{proof}
By \cref{DualityGiveCoxeterNumber}, 
(\ref{B}) implies (\ref{C}) and (\ref{D})
as
$$e|\A|=h=\tfrac{1}{n}\sum_{H\in\A}(1+b_H)e_H
 \leq \tfrac{1}{n}\sum_{H\in\A}n\ts e = e|\A|$$
forcing $b_H=n-1$ and $e_H=e$ for all $H$ in $\A$.
 Likewise, 
(\ref{C}) implies  (\ref{D}) 
by \cref{DualityGiveCoxeterNumber}.
Lastly,
(\ref{D}) implies 
$G$ is a duality group with $h=e|\A|=\sum_{H\in\A}e_H$
and
the hyperplanes
in $\A$ all lie in the same orbit under the action of $G$
by Corollaries~4.2~and~5.6 (see also Remark~4.3) of~\cite{HansonShepler2024}.
So $e|\A|=\sum_{H\in \A} e_H=\deg\delta$ and 
(\ref{B}) and (\ref{C}) hold.
\end{proof}

\vspace{3ex}

\begin{remark}
\label{OneHyperplaneRemark}
{\em 
If $W\subset \GL(V)$ is a reflection 
group 
with transvection root space for each reflecting hyperplane maximal,
then $W$ is indecomposable.
In this case, if either 
$(S\ot V^*)^W$  or 
$(S\ot V)^W$ is free over $S^W$,
then so is the other by Corollary 5.6 of~\cite{HansonShepler2024}.
\cref{TFAE-Disc-Duality} then implies that
$W$ is a discriminant-duality group.
}
\end{remark}

\vspace{2ex}

We consider an example of a modular
duality group arising from a Coxeter group.
We know of no examples
of a duality group
in the modular setting that is
not discriminant-duality other
than those that arise from
duality groups over $\mathbb{R}$ or $\CC$.

\vspace{2ex}

\begin{example}
\label{NonDiscrminantDuality}
\emph{
Consider the symmetric group $W=\mathfrak{S}_n$ acting on $V=\FF^n$
for $\characteristic\FF=p$ dividing $n$.
Then $W$ is an indecomposable reflection group
with hyperplane arrangement $\A$ defined by
$Q=\prod_{1\leq i<j\leq n}(x_i-x_j)\, 
$, and
$S^W$ is a polynomial algebra generated by the elementary symmetric functions as in the classical case.
Here
$(S\ot V^*)^W$ and $(S\ot V)^W$ are both free $S^W$-modules with bases
given (respectively) by
\vspace{0.5ex}
$$
\omega_i = \sum_{j=1}^n x_j^{\,i-1}\otimes x_j\, ,
\qquad\text{ and }\qquad
\theta_i = \sum_{j=1}^n x_j^{\,n-i}\otimes v_j\, ,
\qquad\text{ for }
1\le i\le n\, .
$$
\vspace{0.5ex}
\noindent Hence, $W$ is a duality group with $h=n-1$.
This is not a discriminant-duality
group (except when $n=p=2$) since $b_H=1$ when $p=2$ and $b_H=0$ otherwise. Note that when $p>2$, the group is transvection free, but the transpositions are transvections when $p=2$.
}
\end{example}

\vspace{2ex}

\begin{remark}
\label{DiscriminantDualityIsNotCoxeter}
{\em
Suppose $n>1$.
If $G$ is an irreducible Coxeter or well-generated complex reflection group,
then it is duality but 
cannot be discriminant-duality: the Coxeter number
is strictly less than the degree of the discriminant polynomial.
Indeed,
if $G$ is a discriminant-duality group, then \cref{TFAE-Disc-Duality} implies that
$G$ contains at least one transvection,  
so $\characteristic \FF > 0$
and $G$ is not a Coxeter or complex 
reflection group.
}
\end{remark}

\vspace{3ex}

We end by considering Nakajima's example~\cite{Nakajima1979}
of a reflection group $W$
whose ring of invariant polynomials is not a polynomial algebra,
and we argue that both
$(S\ot \Wedge V^*)^W$
and
$(S\ot \Wedge V)^W$
are nonfree modules over $S^W$
although
$(S\ot V^*)^W$
and
$(S\ot  V)^W$
are both free over $S^W$,
see~\cite[Example~20]{Kemper1996}
and~\cite[Example~6.9]{HansonShepler2024}.

\vspace{3ex}

\begin{example}
\label{NotFree}
{\em
Let $V=\FF_3^4$ and $W\subset\GL(V)$ be the
indecomposable reflection group
given by
\vspace{0.5ex}
$$
W=\left\{
\begin{psmallmatrix}
1&0&0&0\\
0&1&0&0\\
a&c&1&0\\
c&b&0&1
\end{psmallmatrix}
:a,b,c\in\FF_3
\right\}
\, .
$$
\vspace{1ex}

\noindent Then the hyperplane arrangement $\A$ is defined by $Q=x_1^3x_2-x_1x_2^3$,
with $e_H=b_H=1$ for each reflecting hyperplane.
We recall that $S^W$ is not a polynomial algebra, but both $(S\ot V^*)^W$ and $(S\ot V)^W$ are free over $S^W$
with
$$
(m_1,m_2,m_3,m_4)=(0,0,1,3)\qquad\text{and}\qquad
(m_1^*,m_2^*,m_3^*,m_4^*)=(3,1,0,0)\, .$$
Note that $W$ is not a duality group.
A choice of basic $1$-forms is
$$
\begin{aligned}
\omega_1&=1\ot x_1\, ,
\qquad \omega_2=1\ot x_2\, ,
\qquad
\omega_3=x_3\ot x_1+x_4\ot x_2
          -x_1\ot x_3-x_2\ot x_4\, ,     
          \\
\omega_4&=x_3^3\ot x_1+x_4^3\ot x_2
          -x_1^3\ot x_3-x_2^3\ot x_4\, .
\end{aligned}
$$
One may check  
that 
the six products $\omega_i\wedge\omega_j$ together with
$$\eta=1\ot x_1\wedge x_3+1\ot x_2\wedge x_4
$$
are linearly independent modulo $\mathfrak{m}\ts M$ for $\mathfrak{m}=\bigoplus_{i>0}(S^i)^W$
and $M=(S\ot\wedge^2V^*)^W$.
Hence, by the graded Nakayama lemma, the $S^W$-module $(S\ot\wedge^2V^*)^W$ requires at least $7$ generators (greater than its rank of $6$)
and so is not free.
Since $W\subset\SL(V)$ and $\dim V=4$, we have $\wedge^2V\cong\wedge^2V^*$
as $\FF W$-modules, 
so $(S\ot\wedge^2V)^W$ is not free either.
In particular, 
$$(S\ot\wedge V^*)^W \text{ is not free over } S^W
\qquad\text{and}\qquad
(S\ot\wedge V)^W \text{ is not free over } S^W\, .
$$
}
\end{example}

\vspace{3ex}

\section{Divisibility Lemmas}
\label{DivisabilityLemmaSection}

We fix a discriminant-duality
group $G\subset\GL(V)$ acting on $V=\FF^n$ for 
an arbitrary field $\FF$, now
with $\characteristic\FF\neq 2$.
We develop the following somewhat technical lemmas
to use in the next section.

For $m\in\{1,\ldots,n-1\}$
and
$I=\{i_1,\ldots, i_k\}$ with $i_1<\cdots< i_k$,
we write $\sigma=(m\ n)$, a transposition, 
and $\sigma I=\{\sigma(i):i\in I\}$
for the image of $I$ under $\sigma$.
Define $\ep_{I,m}=\pm 1$ by
\begin{equation}\label{xIaction}
\rule[-1ex]{0ex}{3ex}
x_{\sigma I}=\ep_{I,\ts m} \ x_{\sigma(i_1)} \wedge \cdots \wedge x_{\sigma(i_k)}
\qquad\text{and}\qquad
v_{\sigma I}
=
\ep_{I,\ts m} \ v_{\sigma(i_1)} \wedge \cdots \wedge v_{\sigma(i_k)}
\end{equation}
for a fixed
choice of $\FF$-basis $v_1, \ldots, v_n$
of $V$ and dual basis $x_1, \ldots, x_n$
of $V^*$.

Note that part~(5) of the following lemma fails when $\characteristic\FF = 2$.

\vspace{3ex}

\begin{lemma}
\label{ellDivides}
Fix a reflecting hyperplane $H=\ker \ell$
of $G$ 
for $\ell$
in $V^*$ and $0\leq k,r\leq n$.
With respect to some $\FF$-basis $v_1, \ldots, v_n$
of $V$ and dual basis $x_1, \ldots, x_n$
of $V^*$, 
every mixed form 
$$
\eta\ 
=
\sum_{I\in\tbinom{[n]}{k},\ts\, J\in\tbinom{[n]}{r}}
f_{I,\ts J}\ot x_I\ot v_J
\qquad\text{ in }
(S\ot\wedge^k V^*\ot \wedge^r V)^{G} 
$$ 
has polynomial coefficients
$f_{I,\ts J}$ 
divisible by
\begin{enumerate}[itemsep=.25ex]
    \item [(1)] $\ell$ when $n\notin I$ and $n\in J$, unless $e=1$, $I=\varnothing$, and $J=[n]$,
    
    \item[(2)] $\ell^{\ts e-1}$  when $n\in I$ and $n\notin J$,
    
    \item[(3)] $\ell^{\ts e}$  when $n\in I$, $n\in J$, and $I\not\subset J$,
    
    \item[(4)] $\ell^{\ts e}$  when $n\notin I$, $n\notin J$, and $I\not\subset J$,
    
    \item[(5)]  $\ell^{\ts e+1}$  when $n\notin I$, $n\in J$, and $I\not\subset J$.

\end{enumerate}

\vspace{.5ex}

\noindent
In addition,  $f_{I,\ts J}-\ep_{I,\ts m}\,\ep_{J,\ts m}\, f_{\sigma I,\ts \sigma J}$ for $\sigma=(m\ n)$
is divisible by
\begin{enumerate}[itemsep=.25ex]
    \item[(6)] $\ell^{\ts e}$ when $n\in I$, $n\in J$, and $I\subset J$ for $m\notin J$, 

    \item[(7)] $\ell^{\ts e}$  when $n\notin I$, $n\notin J$, and $I\subset J$
    for $m\in I$.
  \end{enumerate}

\vspace{.5ex}

\noindent
And finally, $f_{I,\ts J}+\ep_{I,\ts m}\,\ep_{\sigma' J,\ts m}\,\ep_{\sigma I,\ts m'}\,\ep_{\sigma' J,\ts m'}\,f_{\sigma'\sigma I,\ts \sigma\sigma' J}$ for $\sigma=(m\ n)$ and $\sigma'=(m'\ n)$ is divisible by

\begin{enumerate}
    \item [(8)] $\ell^{\ts e+1}$ when $n\notin I$, $n\in J$, and $I\subset J$ for $m\in I$ and $m'\notin J$.
\end{enumerate}
\end{lemma}

\begin{proof}
We suppress calculation but provide
key signposts for the argument.
We may choose
an $\FF$-basis $v_1, \ldots, v_n$ of $V$ and dual basis
$x_1,\ldots, x_n$ of $V^*$ 
such that $\ell=x_n$
and $G$ contains some transvections $t_1,\ldots, t_{n-1}$ about $H$ with 
root vectors
$v_1,\ldots, v_{n-1}$ which span $H$. Such transvections exist since the transvection root space for each reflecting hyperplane of $G$ is maximal (see \cref{TFAE-Disc-Duality}).
In fact, in this case, we may assume that if
$e=e_H>1$
then $v_n$ is a nonzero
eigenvector of a diagonalizable
reflection $s$ in $G$ about $H$ of maximal
order $e$; otherwise, set $s=1_G$.

We first consider the action of the transvection $t_m$ on $\eta$ for a fixed $m\in\{1,\ldots,n-1\}$.
Set $\sigma=(m\ n)$ and, when appropriate, $\ep_I=\ep_{I,\ts m}$ and $\ep_J=\ep_{J,\ts m}$.
Summing over $I\in\tbinom{[n]}{k}$ and $J\in\tbinom{[n]}{r}$, we expand
$$
t_m(\eta)
=
\sum_{I,J}t_m(f_{I,\ts J})\otimes t_m(x_I)\otimes t_m(v_J)
$$
using \cref{xIaction}
as four sums depending on whether or not
$n\notin I$ and $m\in I$,
and whether or not $n\in J$ and $m\notin J$.
As in the proof
of~\cite[Lemma~A.4]{HansonShepler2024},
we collect terms and then reindex
using $\ep_{I}=\ep_{\sigma I}$ and $\ep_{J}=\ep_{\sigma J}$
to obtain,
after some calculation,
that $t_m(\eta)$ is
$$\begin{aligned}
&\sum_{\substack{I,\ts J:\\(n\notin I \text{ or } m\in I),\\(n\in J\text{ or }m\notin J)}}
t_m(f_{I,\ts J})
\otimes x_I\otimes v_J
\qquad
+ \qquad
\sum_{\substack{I,\ts J:\\(n\notin I\text{ or }m\in I),\\n\notin J,\, m\in J}}
\big(t_m(f_{I,\ts J})+\ep_J\,t_m(f_{I,\ts \sigma J})\big)\ot x_I\ot v_J
\\
+&
\sum_{\substack{I,\ts J:\\n\in I,\, m\notin I,\\(n\in J\text{ or } m\notin J)}
}\big(t_m(f_{I,\ts J})-\ep_I\,t_m(f_{\sigma I,\ts J})\big)\ot x_I\ot v_J
\\
+&\
\sum_{\substack{I,\ts J:\\n\in I,\, m\notin I,\\ n\notin J,\, m\in J}} 
\big(t_m(f_{I,\ts J})+\ep_J\,t_m(f_{I,\ts \sigma J})-\ep_I\,t_m(f_{\sigma I,\ts J})-\ep_I\,\ep_J\,t_m(f_{\sigma I,\ts \sigma J})\big)\ot x_I\ot v_J\, .
\end{aligned}$$
Since $\eta$ is $G$-invariant, we may equate the polynomial coefficients of $\eta$
and $t_m(\eta)$ and solve for the $t_m(f_{I,\ts J})$ to conclude, after more tedious calculation,
that 
{\small
$$
t_m(f_{I,\ts J})=
\begin{cases}
f_{I,\ts J}
&\text{for } (n\notin I\text{ or }m\in I),\ (n\in J\text{ or }m\notin J)\, ,
\\
f_{I,\ts J}-\ep_J\,f_{I,\ts \sigma J}
&\text{for } (n\notin I\text{ or } m\in I),\ n\notin J,\ m\in J\, ,
\\
f_{I,\ts J}+\ep_I\,f_{\sigma I,\ts J}
&\text{for } n\in I,\  m\notin I,\  (n\in J\text{ or }m\notin J)\, ,
\\
f_{I,\ts J}-\ep_J\,f_{I,\ts\sigma J}+\ep_I\,f_{\sigma I,\ts J}-\ep_I\,\ep_J\,f_{\sigma I,\ts \sigma J}
&\text{for } n\in I,\ m\notin I,\ n\notin J,\ m\in J\, .
\end{cases}
$$
}

Next, we consider the action of $s$ on $\eta$. 
Note that $s$ is diagonal, say with $\det (s)=\lambda$
of order $e\geq 1$. 
Summing over $I\in\tbinom{[n]}{k}$ and $J\in\tbinom{[n]}{r}$ again, we compute that $s(\eta)$ is
$$
\begin{aligned}
\sum_{I,J} s(f_{I,\ts J})\otimes s(x_I)\otimes s(v_J)
&=
\sum_{\substack{I,\ts J :\\
n\notin I,\, n\notin J}}
s(f_{I,\ts J})\otimes x_I\otimes v_J\ 
+\sum_{\substack{I,\ts J :\\
n\notin I,\, n\in J}}
\lambda\,s(f_{I,\ts J})\otimes x_I\otimes v_J\\
&
\;+\sum_{\substack{I,\ts J :\\
n\in I,\, n\notin J}}
\lambda^{-1}s(f_{I,\ts J})\otimes x_I\otimes v_J\ 
+\sum_{\substack{I,\ts J :\\
n\in I,\, n\in J}}s(f_{I,\ts J})\otimes x_I\otimes v_J.
\end{aligned}
$$
Again, $\eta$ is $G$-invariant, so we equate the polynomial coefficients of $\eta$ and $s(\eta)$ to obtain
$$
s(f_{I,\ts J})=
\begin{cases}
f_{I,\ts J}
&\text{for $n\notin I$ and $n\notin J$},
\\
\lambda^{-1}f_{I,\ts J}
&\text{for $n\notin I$ and $n\in J$},
\\
\lambda\,f_{I,\ts J}
&\text{for $n\in I$ and $n\notin J$},
\\
f_{I,\ts J}
&\text{for $n\in I$ and $n\in J$}.
\end{cases}
$$

We  recall some basic facts (see~\cite[Lemmas A.1,~A.2]{HansonShepler2024}).
First, for any reflection $g$ about $H=\ker \ell$ and any polynomial $f$ in $S$, $\ell$ divides $g(f)-f$. 
Furthermore, it is not difficult to see that if $g$ is a transvection and $\ell^k$ divides $f$ for some $k\geq 1$, then $\ell^{k+1}$ divides $g(f)-f$. 
(The second claim of~\cite[Lemma~A.1]{HansonShepler2024} assumed the reflection was
a transvection.)
Next, recall that if $s(f)=\lambda^{-k}f$, then each monomial of $f$ has degree in $\ell=x_n$ 
congruent to $k$ mod $e$.

We prove part~(1), and note that parts~(2), (3), and (4) follow similarly. Fix $I,J$ with $n\notin I$ and $n\in J$.
Then $\ell$ divides $f_{I,\ts J}$ in each of the following cases:
If $e>1$, then 
the claim follows from $s(f_{I,\ts J})=\lambda^{-1} f_{I,\ts J}$.
If there is an $m\in I$, then the claim follows from 
$t_m(f_{\sigma I,\ts J})-f_{\sigma I,\ts J}=\ep_I\,f_{I,\ts J}$.
Finally, if there is an $m\notin J$, then the claim follows from 
$t_m(f_{I,\ts \sigma J})-f_{I,\ts \sigma J}=-\ep_J\,f_{I,\ts J}$, 
completing the proof of part~(1).

Next, for part~(5), fix $I,J$ with $n\notin I$, $n\in J$, and $I\not\subset J$. We will show $\ell^2=x_n^2$ divides $f_{I,\ts J}$; 
then $s(f_{I,\ts J})=\lambda^{-1} f_{I,\ts J}$ will imply that $\ell^{\ts e+1}$ divides $f_{I,\ts J}$.
Suppose instead that $x_n^2$ does not divide $f_{I,\ts J}$.
Notice that $x_n$ divides $f_{I,\ts J}$ by part~(1),
so some monomial $M$ of degree $1$ in $x_n$ appears in $f_{I,\ts J}$ with nonzero coefficient $c\in \FF$.
For $m\in I\setminus J$, 
$t_m(f_{I,\ts J})=f_{I,\ts J}$ implies the degree in $x_m$ of $M$ is a multiple of $p=\characteristic\FF$. Then
$$
t_m(f_{\sigma I,\ts J})
-f_{\sigma I,\ts J}
=\ep_I\,f_{I,\ts J}
\quad\text{and}\quad
t_m(f_{I,\ts \sigma J})-f_{I,\ts \sigma J}
=
-\ep_J\,f_{I,\ts J}\,,
$$
and the monomial $Mx_m/x_n$ must appear in $f_{\sigma I,\ts J}$ and $f_{I,\ts \sigma J}$ with nonzero coefficients $-\ep_I\ts c$ and $\ep_J\ts c$, respectively 
(see~\cite[Lemma~A.3]{HansonShepler2024}).
Hence, $Mx_m/x_n$ appears in $-\ep_J\,f_{\sigma I,\ts J}+\ep_I\,f_{I,\ts \sigma J}$ with nonzero coefficient $2\ts \ep_I\ts \ep_J\ts  c$  (as $\characteristic\FF\neq 2$), so $x_n$ does not divide $-\ep_J\,f_{\sigma I,\ts J}+\ep_I\,f_{I,\ts \sigma J}$. However, 
recall that $x_n$ divides 
$f_{I,\ts J}$ and that
$$
t_m(f_{\sigma I,\ts \sigma J})
-f_{\sigma I,\ts \sigma J}=-\ep_J\,f_{\sigma I,\ts J}+\ep_I\,f_{I,\ts \sigma J}-\ep_I\,\ep_J\,f_{I,\ts J}
\, .
$$
This implies $x_n$ does divide $-\ep_J f_{\sigma I,\ts J}
+
\ep_I\,f_{I,\ts \sigma J}$, a contradiction. Thus $x_n^2$ divides $f_{I,\ts J}$, and the claim follows.

We prove part~(6), and note that part~(7) follows similarly.
Fix $I,J$ with $n\in I$, $n\in J$, and $I\subset J$. 
Then $\ell$ divides $f_{\sigma I,\ts J}$ by part~(1) and, for $m\notin J$,
$$
t_m(f_{I,\ts \sigma J})-f_{I,\ts \sigma J}
=-\ep_J\,f_{I,\ts J}+\ep_I\,f_{\sigma I,\ts \sigma J}-\ep_I\,\ep_J\,f_{\sigma I,\ts J}\, .
$$ 
Thus
$\ell$ divides
$f_{I,\ts J}-\ep_I\,\ts \ep_J\,f_{\sigma I,\ts \sigma J}$,
and the claim follows from 
$s(f_{I,\ts J})=f_{I,\ts J}$ and 
$s(f_{\sigma I,\ts \sigma J})
=
f_{\sigma I,\ts \sigma J}$.

Finally, for part~(8),
fix $I,J$ with $n\notin I$, $n\in J$, and $I\subset J$. For $m\in I$ and $m'\notin J$ with $\sigma=(m\ n)$ and $\sigma'=(m'\ n)$,
part~(7) implies
$\ell^{\ts e}$ divides
$$
f:=f_{I,\ts \sigma' J}
-\ep_{I,\ts m}\,\ep_{\sigma' J,\ts m}\,
f_{\sigma I,\ts \sigma\sigma' J}
\, .$$
So $\ell^{\ts e+1}$ must divide
$t_{m'}(f)-f$, and the claim follows since
$$
t_{m'}(f_{I,\ts \sigma' J})-f_{I,\ts \sigma' J}
=
-\ep_{\sigma' J,\ts m'}\,f_{I,\ts J}
\quad\text{and}\quad
t_{m'}(f_{\sigma I,\ts \sigma\sigma' J})
-f_{\sigma I,\ts \sigma\sigma' J}
=
\ep_{\sigma I,\ts m'}\,
f_{\sigma'\sigma I,\ts \sigma\sigma' J}.
$$
\end{proof}

\begin{remark}\label{ExtremeCase}
{\em 
Notice that if $e=1$, $k=0$, and $r=n$, then
$$(S\ot \wedge^0 V^*\ot \wedge^n V)^G
\ =\ 
(S\ot \FF\ot \detv)^G 
\ \cong\ S^G$$
for $\det_V$ indicating
the $1$-dimensional $\FF$-vector space
carrying the determinant character of $G$ acting on $V$,
$\detv: G \rightarrow \FF^{\cross}$,
$g\mapsto \det(g)$.  Here
we use the fact that $\detv$ is the trivial character
when all reflections in $G$ are nondiagonalizable.

}
\end{remark}

\vspace{2ex}

\begin{lemma}
\label{detdivides}
For any $\eta_1,\ldots,\eta_d$ in 
$(S\ot \wedge^k V^*\ot \wedge^r V)^G$ with $d=\tbinom{n}{k}\tbinom{n}{r}$ for $0\leq k, r\leq n$, 
the determinant
of $\coef(\eta_1,\ldots,\eta_d)$ is divisible by $Q=\prod_{H\in\mathcal{A}}\ell_H$ to the power
$$
\tbinom{n-1}{k}\tbinom{n-1}{r-1}
-\tbinom{n-1}{k-1}\tbinom{n-1}{r}
+e\tbinom{n}{k}\tbinom{n}{r}-e\tbinom{n}{r-k}
\, ,
$$
unless $e=1$, $k=0$, and $r=n$.
\end{lemma}
\begin{proof} 
Suppose we are not in the case when $e=1$, $k=0$, and $r=n$.
The columns of $\coef(\eta_1,\ldots,\eta_d)$ are indexed
by pairs of index sets
$I\in \tbinom{[n]}{k}$
and $J\in \tbinom{[n]}{r}$, and
\cref{ellDivides} 
implies the following for each
$H=\ker\ell_H$ in $\mathcal{A}$:
\begin{itemize}
    \item Part~(1) implies $\ell_H$ divides a set $A_1$ of $\tbinom{n-1}{k}\tbinom{n-1}{r-1}$ columns,
    \item Part~(2) implies $\ell_H^{\ts e-1}$ divides a set $A_2$ of $\tbinom{n-1}{k-1}\tbinom{n-1}{r}$ columns,
    \item Part~(3) implies $\ell_H^{\ts e}$ divides a set $A_3$ of $\tbinom{n-1}{k-1}\tbinom{n-1}{r-1} - \tbinom{n-1}{k-1}\tbinom{n-k}{r-k}$ columns,
    \item Part~(4) implies $\ell_H^{\ts e}$ divides a set $A_4$ of $\tbinom{n-1}{k}\tbinom{n-1}{r} - \tbinom{n-1}{k}\tbinom{n-k-1}{r-k}$ columns,
    \item Part~(5) implies $\ell_H^{\ts e+1}$ divides a set $A_5$ of $\tbinom{n-1}{k}\tbinom{n-1}{r-1} - \tbinom{n-1}{k}\tbinom{n-k-1}{r-k-1}$ columns,
\end{itemize}
after changing the $\FF$-basis of $V$.

To use parts~(6), (7), and (8),  
we perform column operations using
some fixed columns 
which do not
get replaced.
For each $N\in \tbinom{[n]}{r-k}$, fix 
a pair $I_0\in\tbinom{[n]}{k}$ and $J_0\in\tbinom{[n]}{r}$ with 
$I_0\subset J_0$ and $J_0\setminus I_0=N$.
Then for all pairs $(I,J)\neq(I_0,J_0)$ with $I\subset J$ and $J\setminus I=N$,
we replace the $(I,J)$-column by itself plus a multiple of the
fixed
$(I_0,J_0)$-column.
When $n\notin N$,
we choose this constant
so that,
after this replacement,
the $(I,J)$-column
is divisible by 
$\ell_H^{\ts e}$  
by repeated applications of 
parts~(6) and (7) of \cref{ellDivides}.
Specifically,
we choose a string of appropriate transpositions $\sigma_1, \ldots, \sigma_t$
each of the form $(m\ n)$ for some $m$ so that $\sigma_t\cdots\sigma_2\sigma_1(I)=I_0$ and $\sigma_t\cdots\sigma_2\sigma_1(J)=J_0$
(see \cref{repeatedexample}).
When $n\in N$, 
we similarly choose the constant so
that the $(I,J)$-column is divisible by 
$\ell_H^{\ts e+1}$ after the replacement 
using repeated applications of part~(8) of \cref{ellDivides}.

Thus we may assume
$\ell_H^{\ts e}$ divides
a set $A_6$ of columns
and $\ell_H^{\ts e+1}$ divides
a set $A_7$ of columns with 
$|A_6|+|A_7|=
\tbinom{n}{k}\tbinom{n-k}{r-k}-\tbinom{n}{r-k}$,
the number of columns
indexed by $I,J$ with $I\subset J$
that are not indexed by any of the fixed $(I_0,J_0)$ pairs.
Note that $A_6$ and $A_7$ are empty when
$k> r$.

One may verify from the conditions in each part of \cref{ellDivides} that $A_1$, $A_2$, $A_3$, $A_4$, $A_6$ are pairwise disjoint, $A_5\subset A_1$,
$A_7\subset A_1$, and $A_5\cap A_7=\varnothing$.
Hence
$\det\coef(\eta_1,\ldots,\eta_d)$ is divisible by $\ell_H$ to the power 
$$|A_1|+(e-1)|A_2|+e\big(|A_3|+|A_4|+|A_5|+|A_6|+|A_7|\big)
\, .
$$
The claim then follows as the $\ell_H$ for $H\in\A$ are pairwise coprime.
\end{proof}

In the proof of \cref{detdivides}, we relied on repeated applications of parts~(6), (7), and (8) 
of \cref{ellDivides} to show divisibility for particular columns after column operations. 
We provide an example which uses parts~(6) and (7). Using part~(8) is similar.

\vspace{1ex} 

\begin{example}
\label{repeatedexample}
{\em
Fix $n=5$, $k=2$, $r=3$, and $\coef(\eta_1,\ldots,\eta_d)$ as in \cref{detdivides}.
For $N=\{2\}$, 
say we fix
$I_0=\{1,3\}$ and $J_0=\{1,2,3\}$.
Consider the $(I,J)$-column 
for $I=\{1,4\}$ and $J=\{1,2,4\}$.
Then for any $\eta=\eta_i$ 
with polynomial coefficients $f_{I,\ts J}$ 
and hyperplane $H=\ker\ell$ as in \cref{ellDivides},
part~(7)
implies that 
$\ell^{\ts e}$ divides $f_{I,\ts J}-f_{\sigma_1 I,\ts \sigma_1 J}$ 
for $\sigma_1=(4\ 5)$,
and
part~(6) 
implies that $\ell^{\ts e}$ divides 
$$
f_{\sigma_1 I,\ts \sigma_1 J}-f_{\sigma_2\sigma_1 I,\ts \sigma_2\sigma_1 J}=f_{\sigma_1 I,\ts \sigma_1 J}-f_{I_0,\ts J_0}
$$
for $\sigma_2=(3\ 5)$.
Thus
$\ell^{\ts e}$ divides $f_{I,\ts J}-f_{I_0,\ts J_0}$, and the $(I,J)$-column is divisible by $\ell^{\ts e}$ after an appropriate replacement using the $(I_0,J_0)$-column.

}
\end{example}

\vspace{1ex}


\section{Invariant Theory of Discriminant-Duality Groups}
\label{InvariantTheorySection}
We again fix a discriminant-duality group $G\subset\GL(V)$ acting on $V=\FF^n$ for an arbitrary field $\FF$ with $\characteristic\FF\neq 2$.
We recall a twisted wedge product which exhibits the space of invariant differential forms as an exterior algebra
as well as a method of constructing dual sets of basic $1$-forms and basic derivations. 
We then identify the structure of the invariant mixed forms of fixed exterior ranks in terms of a complementary index function
and provide a Jacobian criterion for our setting.
We consider the overall structure
of the algebra of invariant mixed forms in the next section.

\vspace{1.5ex}

\subsection*{Twisted wedging}
We use the twisted wedge product from~\cite{HartmannShepler}
in the setting of discriminant-duality groups,
noting that the transvection root space for each reflecting hyperplane of $G$ is maximal by \cref{TFAE-Disc-Duality}.
For $\omega,\omega'\in (S\ot \wedge V^*)^G$ of nonzero rank, 
the discriminant polynomial $$
\delta=\prod_{H\in \A} \ell_H^{\,e_H}
$$
divides the wedge product $\omega\wedge\omega'$ (see~\cite[Lemma~6]{HartmannShepler}),
and we set
\begin{equation}\label{TwistingWedgingDef}
\omega\curlywedge \om'
=
\frac{\om \wedge \om'}{\delta}
=
\frac{\om \wedge \om'}{Q^e}
\, .
\end{equation}
When either $\omega$ or $\omega'$ has rank $0$,
we set $\omega\curlywedge\omega':=\omega\cdot\omega'$.
For $\om_1,\ldots,\om_n$ in $(S\ot V^*)^G$ and 
$I=\{i_1, \ldots, i_k\}$ with $i_1<\cdots< i_k$, we define
$$
\omega_I^{\curlywedgeup}:=\omega_{i_1}\curlywedge\cdots\curlywedge\omega_{i_k}
$$
with $\omega_I^{\curlywedgeup}=1\ot 1$ for $I=\varnothing$.
The following proposition is~\cite[Theorem~10]{HartmannShepler} 
in our setting. 

\vspace{1.5ex}

\begin{proposition}
\label{twistedwedging}
Any set $\omega_1,\ldots,\omega_n$ of basic $1$-forms generates $(S\ot \wedge V^*)^G$ as a free exterior algebra over $S^G$ via the twisted wedge product:
$$
(S\ot\wedge V^*)^G=\bigcurlywedge_{S^G}\{\om_1,\ldots,\om_n\}\, 
=
S^G\text{-span}
\{ \om_{i_1}\curlywedge \cdots \curlywedge \om_{i_k}:
1\leq i_1<\cdots<i_k\leq n\}\, .
$$
\end{proposition}

\vspace{2ex}

\subsection*{Dualizing maps}
We use dualizing/contraction maps related to the Hodge dual operator: 
Define $\FF$-linear  maps
$$
\Phi:\wedge^{n-1}V\longrightarrow V^*
\qquad\text{ and }\qquad
\Psi:\wedge^{n-1}V^*\longrightarrow V
$$
by
$$
\Phi(v_1\wedge\cdots\wedge\widehat{v_j}
\wedge\cdots\wedge v_n)=(-1)^{j+1}\, x_j
\qquad\text{ and }\qquad
\Psi(x_1\wedge\cdots\wedge\widehat{x_j}
\wedge\cdots\wedge x_n)=(-1)^{j+1}\, v_j
$$
for an $\FF$-basis $v_1,\ldots,v_n$ of $V$ and dual basis $x_1,\ldots,x_n$ of $V^*$.

\vspace{1.5ex}

We summarize Propositions~5.3 and 5.4
and Remark 5.5 of~\cite{HansonShepler2024}
using \cref{TFAE-Disc-Duality}.

\vspace{1.5ex}

\begin{proposition}
\label{Dual1-Forms}
Basic derivations give basic $1$-forms and vice versa
by dualizing and multiplying/dividing by hyperplanes:
\begin{itemize}[itemsep=1.5ex]
    \item 
If $\theta_1,\ldots,\theta_n$ in
$(S\ot V)^G$ are basic derivations and $n>1$,
then their duals
$\om_1,\ldots, \om_n$ 
in $(S\ot V^*)^G$
defined by
$$
\om_i:=
(-1)^{i+1}\,(1\ot\Phi)(Q^{\ts e-1} \,
\theta_1\wedge\cdots\wedge\widehat{\theta_i}\wedge\cdots\wedge\theta_n)
$$
are basic $1$-forms
and also generate $(S\ot\wedge V^*)^G$ as a free exterior algebra over $S^G$
via the twisted wedge product.
\item
If $\om_1,\ldots,\om_n$ in $(S\ot V^*)^G$ are basic $1$-forms and $n>1$, then 
their duals $\theta_1, \ldots, \theta_n$
in
$(S\ot V)^G$
defined by
$$
\theta_i:=
(-1)^{i+1}\,(1\ot\Psi)
\Big(\frac{\om_1\wedge\cdots\wedge\widehat{\om_i}\wedge\cdots\wedge\om_n}{Q^{\ts e\ts n-e-1}}\Big)
$$
are basic derivations.
\end{itemize}

When $n=1$, the basic $1$-form $\omega_1=x_1^{e-1}\ot x_1$ and the basic derivation $\theta_1=x_1\ot v_1$ are dual. 
\end{proposition}

\vspace{2ex}

\begin{remark}
\label{dualforms}
{\em 
We may define the basic $1$-forms $\om_1,\ldots, \om_n$
dual to the basic derivations $\theta_1,\ldots, \theta_n$
and vice versa
in \cref{Dual1-Forms}
explicitly via their
coefficient matrices
with respect to an $\FF$-basis $v_1,\ldots, v_n$ of $V$
and dual basis $x_1,\ldots, x_n$ of $V^*$:
$$
\begin{aligned}
\coef(\omega_1,\ldots,\omega_n)
& =Q^e\, \coef(\theta_1,\ldots,\theta_n)^{-t}
\, \qquad\text{ and }
\\
\coef(\theta_1,\ldots,\theta_n)
& =
Q^e\, \coef(\omega_1,\ldots,\omega_n)^{-t}
\, ,
\end{aligned}
$$
where $-t$ indicates the inverse transpose
and we normalized 
one of the given $\theta_i$ or $\omega_i$
by a nonzero scalar 
so that 
$$
\begin{aligned}
\det\coef(\theta_1,\ldots,\theta_n)
&= Q
\, ,
\qquad
&&\text{ i.e., } \qquad
&\theta_1\wedge\cdots\wedge\theta_n
&=
Q\ \volv,
\qquad\text{ and }
\\
\det\coef(\om_1,\ldots,\om_n)
&= Q^{\ts en-1}
\, ,
&&\text{ i.e., }
&\om_1\curlywedge\cdots\curlywedge\om_n
&=Q^{\ts e-1}\ \volx
\, .
\end{aligned}
$$
Note that applying this dualization process twice yields the identity map,
recovering the original basic $1$-forms or basic derivations.
}
\end{remark}

\vspace{2ex}

\subsection*{Complementary index functions}

We fix a choice of basic derivations
$\Theta=\{\theta_1,\ldots,\theta_n\}$
and take the dual basic $1$-forms
$\omega_1,\ldots,\omega_n$ of~\cref{Dual1-Forms}.
Also fix $0\le k,r\le n$ and set
$$
\Omega^{k,r}_\Theta
:=
\{
\om_I^{\curlywedgeup}\, \theta^{}_J
:
I\in\tbinom{[n]}{k},
J\in\tbinom{[n]}{r}
\}
\, ,
$$
where $\theta_J=\theta_{j_1}\wedge\cdots\wedge\theta_{j_r}$
for $J=\{j_1,\ldots,j_r\}$ with $j_1<\cdots<j_r$
and $\theta_J=1\ot 1$ for $J=\varnothing$.

In the proof of \cref{isfree}, we construct an $S^G$-basis of $(S\ot \wedge^k V^*\ot \wedge^r V)^G$ by replacing some forms in $\Omega^{k,r}_{\Theta}$ by other forms.
We choose which forms to replace from the set of $\omega^{\curlywedgeup}_I\, \theta^{}_J$ with $I\subset J$
using a complementary function.
We say a function
on index sets
$$
f: \tbinom{[n]}{r-k}
\longrightarrow \tbinom{[n]}{k}
$$
for $k\leq r$
is {\em complementary}
if 
$I\cap f(I)=\varnothing$
for all $I$ in the domain,
and we set 
$$
\Omega^{k,r}_\Theta( f)
:=
\{\om_{f(I)}^{\curlywedgeup}\, \theta^{}_{I\cup f(I)}
:
I\in\tbinom{[n]}{r-k}\}
\
\subset
\
\Omega^{k,r}_{\Theta}
\, .
$$
For $k>r$,
we consider the empty function $f$
to be the only complementary function and set
$$
\Omega^{k,r}_\Theta(f)
:=
\varnothing
\, .
$$
Notice that when $k=0$, a complementary function $f$ must send every $I$ to the empty set,
so each $\om_{f(I)}^{\curlywedgeup}\, \theta^{}_{I\cup f(I)}
=\theta_I$.
Similarly, when $r=n$,
the only complementary function takes each
$I$ to its complement in $[n]$.
Thus
$$
\Omega^{0,r}_\Theta(f)
=
\Omega^{0,r}_\Theta
\qquad\text{ and }\qquad
\Omega^{k,n}_
\Theta(f)
=
\Omega^{k,n}_\Theta
\, .
$$

\vspace{0ex}

\subsection*{Bases of invariant mixed forms}
We now provide bases for the space of invariant mixed forms of fixed exterior ranks 
in terms of the fixed set
of basic derivations $\theta_1,\ldots,\theta_n$.
Recall the dual $1$-forms
$\omega_1,\ldots,\omega_n$ constructed from $\theta_1,\ldots,\theta_n$
and the generalization $d\theta_E^{(k)}$ of the exterior derivative of the Euler derivation (see \cref{dthetaeK}).

\vspace{1.5ex}

\begin{theorem}
\label{isfree}
The $S^G$-module $(S\ot \wedge^k V^*\ot \wedge^r V)^G$ 
is free 
for any $0\leq k, r\leq n$
with basis
$$
\Big(\Omega^{k,r}_\Theta
\setminus
\Omega^{k,r}_\Theta(f)\Big)
\ \cup \ 
\big\{\theta_I\, d\theta_E^{(k)}:I\in\tbinom{[n]}{r-k}\big\}
$$
for  any choice of complementary function 
$
f: \tbinom{[n]}{r-k}
\longrightarrow \tbinom{[n]}{k}$,
\rule[-2ex]{0ex}{2ex}
unless $e=1$, $k=0$, and $r=n$, 
in which case the basis is just 
$Q^{-1}\, \theta_1\wedge\cdots\wedge\theta_n
\doteq
1\ot1\ot\volv$.
\end{theorem}

\begin{proof}
The
$e=1$, $k=0$, and $r=n$ case is trivial as
$(S\ot \wedge^0 V^*\ot \wedge^n V)^G$ is just 
$S^G\ot \FF\ot \detv$ for $\detv:G\to\FF^\times$ the trivial character. So suppose we are not in this case,
and assume
$Q=\det\operatorname{Coef}(\theta_1,\ldots,\theta_n)$
without loss of generality.

Fix a complementary function $f$, let $\B$ be the proposed
basis in the statement,
and set 
$$
\Delta(\B)=\sum_{\eta \in \B}
\deg \eta
\, ,
\qquad
\qquad
\Delta(\Omega^{k,r}_\Theta)=\sum_{\eta \in \Omega^{k,r}_\Theta}
\deg \eta
\, ,
$$
and
$$
\hat\Delta_G=
\hat\Delta
:=|\mathcal{A}|\
\Big(\tbinom{n-1}{k}\tbinom{n-1}{r-1}
-\tbinom{n-1}{k-1}\tbinom{n-1}{r}
+e
\tbinom{n}{k}\tbinom{n}{r}
-e 
\tbinom{n}{r-k}
\Big)\, .
$$
Note that  $\Omega^{k,r}_\Theta$ is independent over $\F(S)$, see~\cite[Section~2.14]{HansonShepler2024}.
Indeed, if a sum 
$\sum_{I,J} h_{I,J}\,
\om_I^{\curlywedgeup}\, \theta^{}_J
$ 
of mixed forms 
of fixed exterior ranks
vanishes, we may fix an $I$ and $J$
and multiply by the mixed form with complementary
indices to show that the coefficient $h_{I,J}$
in $\F(S)$ is zero.
We now
show that $\B$ is also independent and compare $\Delta(\B)$ and $\Delta(\Omega^{k,r}_\Theta)$.

For  $k=0$,
observe that
each $\theta_I\,d\theta_E^{(0)}=\theta_I$ as $d\theta_E^{(0)}=1\ot1\ot 1$, so
$\B=\Omega^{0,r}_\Theta$ is $\F(S)$-independent and
$
\Delta(\B)=\Delta(\Omega^{0,r}_\Theta)$.

Now suppose $k>0$.
We claim that $\B$ is independent over $\F(S)$
by showing that it results from a set of replacements
in $\Omega^{k,r}_\Theta$ that preserve independence.
For any matrix $C$ and any pair $I,J\in\tbinom{[n]}{k}$, write $C_{IJ}$
for the
determinant of the minor matrix with rows $I$ and columns $J$.  
Set $N=\coef(\omega_1,\ldots,\omega_n)$ and $M=\coef(\theta_1,\ldots,\theta_n)$,
so 
$N = Q^e\, M^{-t}$ (see \cref{dualforms}).
Then for $L,J\in \binom{[n]}{k}$,
$$
\om_L^{\curlywedgeup}
=
\sum_{J \in 
\tbinom{[n]}{k}}
Q^{-e(k-1)}\, N_{LJ} \ot x_J\ot 1
\quad\text{and}\quad
\theta_L 
= \sum_{J \in 
\tbinom{[n]}{k}}
M_{LJ} \ot 1\ot v_J\, ,
$$
with
$$
Q^{-e(k-1)} 
\, N_{LJ} 
= Q^{-e(k-1)}\, (Q^e\, M^{-t})_{LJ}
=
Q^{-e(k-1)}\, Q^{e\ts k}\, (M^{-t})_{LJ}
=Q^{e}\, (M^{-1})_{J L}
\, .
$$
Then
$$
\begin{aligned}
\sum_{L\in\tbinom{[n]}{k}} \om_L^{\curlywedgeup}\, \theta^{}_L
&=
\sum_{L\in\tbinom{[n]}{k}} 
\sum_{J,J'\in\tbinom{[n]}{k}} 
(
Q^{e}\, (M^{-1} )_{J L}
\ot x_J \ot 1 ) \cdot 
(M_{LJ'}\ot 1 \ot v_{J'})
\\ &=
\rule{0ex}{3ex}
\sum_{L\in\tbinom{[n]}{k}} 
\sum_{J,J'\in\tbinom{[n]}{k}} 
Q^{e}\, (M^{-1})_{JL}
\, M_{LJ'}
\ot x_J \ot v_{J'}
\, .
\end{aligned}
$$
By a generalization of the Cauchy--Binet formula,
this is just
$$
\begin{aligned}
Q^{e}
\sum_{J,J'\in\tbinom{[n]}{k}} 
\Big(\sum_{L\in\tbinom{[n]}{k}} 
(M^{-1})_{J L}
\ M_{LJ'}
\Big)
\ot x_J \ot v_{J'}
&=
Q^{e}
\sum_{J,J'\in\tbinom{[n]}{k}} 
(M^{-1}\, M)_{JJ'}\ot x_J \ot v_{J'}
\\ &=
Q^{e}
\sum_{J\in\tbinom{[n]}{k}} 
1 \ot x_J \ot v_{J}
\  =\ 
Q^{e}\
d\theta_E^{(k)}
\, .
\end{aligned}
$$
Hence, for each $J\in\tbinom{[n]}{r-k}$, 
\begin{equation}\label{ReplacementAllowingLaw}
\begin{aligned}
Q^e\, \theta_J \, d\theta_E^{(k)}
\ =\ 
\theta_J
\sum_{L\in\tbinom{[n]}{k}} 
\om_L^{\curlywedgeup}\, \theta^{}_L
\ =
\sum_{L:J\cap L=\varnothing} \pm\, \om_L^{\curlywedgeup}\, \theta^{}_{J\cup L}\, ,
\end{aligned}
\end{equation}
where the $\pm$ arises from $\theta_J\wedge\theta_L=\pm\,\theta_{J\cup L}$.

Recall that $J\cap f(J)=\varnothing$ for each 
$J\in\tbinom{[n]}{r-k}$ as the function $f:\tbinom{[n]}{r-k}\to\tbinom{[n]}{k}$ is complementary.
\cref{ReplacementAllowingLaw} then implies that we may make the replacement
$$
\omega_{f(J)}^{\curlywedgeup}\, \theta^{}_{J\cup f(J)}
\quad \longmapsto \quad
\theta_{J}\, d\theta_E^{(k)}
$$
in the set $\Omega^{k,r}_\Theta$
while maintaining independence 
over $\mathcal{F}(S)$.
In fact,
if $\omega_{L}^{\curlywedgeup}\, \theta^{}_{J\cup L}= \omega_{L'}^{\curlywedgeup}\, \theta^{}_{J'\cup L'}$
for some $J,J'\in\tbinom{[n]}{r-k}$ and $L$, $L'
\in\tbinom{[n]}{k}$, 
then $J\cap L= J'\cap L'
=\varnothing$ implies
$J=J'$.
Hence, we may simultaneously make such replacements
in $\Omega^{k,r}_\Theta$
over all $J\in\tbinom{[n]}{r-k}$ 
to obtain the set $\B$ 
while maintaining $\F(S)$-independence.

We also note that 
$\deg(\theta_{J}\, d\theta_E^{(k)})
=
\deg(\omega_{f(J)}^{\curlywedgeup}\, \theta^{}_{J\cup f(J)})-e\,|\A|$ in \cref{ReplacementAllowingLaw},
so 
$$
\Delta(\B)=\Delta(\Omega^{k,r}_\Theta)
-|\A|\, e\, \tbinom{n}{r-k}
$$ 
after making all
$\tbinom{n}{r-k}$ indicated replacements.

Thus, $\B$ is $\F(S)$-independent for all $k$, and
\begin{equation}
\label{BintermsofOmegaKRtheta}
\Delta(\B)
= 
\begin{cases}
\Delta(\Omega^{k,r}_\Theta)
& \quad\text{ when } k=0\, ,
\\
\rule{0ex}{3.5ex}
\Delta(\Omega^{k,r}_\Theta)
-|\A|\, e\, \tbinom{n}{r-k}
& \quad\text{ when } k>0 
\, .
\end{cases}
\end{equation}
Using \cref{DeltaEasyCases} with $b_H=n-1$ and $e_H=e$ for each $H$ in $\A$ (see \cref{TFAE-Disc-Duality}), we conclude that
$$
\sum_{i=1}^n \deg\omega_i
=
|\A|\, (en-1)\qquad\text{and}\qquad
\sum_{i=1}^n\deg\theta_i=|\A|\, .
$$
Thus, $\Delta(\Omega^{k,r}_\Theta)$ is $|\A|\tbinom{n-1}{r-1}$ when $k=0$, and otherwise is
$$
\begin{aligned}
\Delta(\Omega^{k,r}_\Theta)&=\tbinom{n}{r}\sum_{I\in\tbinom{[n]}{k}}\deg\omega_I^{\curlywedgeup}+\tbinom{n}{k}\sum_{J\in\tbinom{[n]}{r}}\deg\theta_J\\
&=\tbinom{n}{r}\tbinom{n-1}{k-1} \sum_{i=1}^n \deg\omega_i - \tbinom{n}{r} \tbinom{n}{k} e (k-1)|\A|
+\tbinom{n}{k}\tbinom{n-1}{r-1}\sum_{j=1}^n\deg \theta_j\\
&=|\A|\Big(\tbinom{n-1}{k}\tbinom{n-1}{r-1}-\tbinom{n-1}{k-1}\tbinom{n-1}{r}+e\tbinom{n}{k}\tbinom{n}{r}\Big)
\end{aligned}
$$
as $n\tbinom{n-1}{k-1}=k\tbinom{n}{k}$. 
Thus
$\Delta(\B)=\hat\Delta=\hat\Delta_G$ 
for all $k$
by \cref{BintermsofOmegaKRtheta}.

If $G=G_H$ fixes a single hyperplane
$H$ in $\A$, then
$(S\ot \wedge^k V^*\ot \wedge^r V)^{G_H}$ is a free $S^{G_H}$-module by~\cite[Proposition~6]{BroerChuai}
and 
$$
\hat\Delta_{G_H}
\ =\ 
\Delta(\B)
\ \geq\ 
\Delta_{G_H}(\wedge^k V^*\ot\wedge^rV)
$$ 
since $|\B|=\tbinom{n}{k}\tbinom{n}{r}=\dim_\FF(\wedge^k V^*\ot\wedge^r V)$ and $\B$ is $\F(S)$-independent.
On the other hand,  we notice 
in this case that 
$\hat\Delta_{G_H}$ is precisely the expression in \cref{detdivides} with $|\A|=1$, which implies 
$$
\hat\Delta_{G_H}\leq \Delta_{G_H}(\wedge^k V^*\ot\wedge^rV)
\, .
$$
Thus
$
\hat\Delta_{G_H}
=
\Delta_{G_H}(\wedge^k V^*\ot\wedge^rV)
\, . 
$

For general $G$, recall that
$e=e_H$ for each $H\in\A$ 
by \cref{TFAE-Disc-Duality}. 
Also note that each $G_H$ for $H$ in $\A$ is itself a discriminant-duality group (see \cref{OneHyperplaneRemark}), 
so
$$
\Delta(\B)
=\hat\Delta_G
=\sum_{H\in\A} \hat\Delta_{G_H}
=\sum_{H\in\A} 
\Delta_{G_H}(\wedge^k V^*\ot\wedge^rV)\, .
$$
Therefore, the sum of the degrees of the elements in the $\F(S)$-independent set $\B$ matches the necessary pre-ordained degree,
and the claim follows by~\cite[Theorem~3]{BroerChuai} (see \cref{BroerChuai}).
\end{proof}

\vspace{2.5ex}

We provide a small example with a particular complementary function.

\vspace{2.5ex}

\begin{example}{\em 
\label{smallexample}
Say $n=4$, $k=2$, and $r=3$.
Then \cref{isfree} affords the following
as an $S^G$-basis for $(S\ot \wedge^2 V^*\ot \wedge^3 V)^G$:
\vspace{0.5ex}
$$
\omega^{\curlywedgeup}_{i,j}\, \theta^{}_{a, b, c}
\qquad\text{ for }\quad
1\leq i<j\leq 4
\ \text{ and }\
1\leq a<b<c\leq 4\, ,
$$
but with
$$
\omega^{\curlywedgeup}_{2,3}\, \theta^{}_{1,2,3},\ \
\omega^{\curlywedgeup}_{1,3}\, \theta^{}_{1,2,3},\ \
\omega^{\curlywedgeup}_{1,2}\, \theta^{}_{1,2,3},\ \
\omega^{\curlywedgeup}_{1,2}\, \theta^{}_{1,2,4}
\, 
$$
replaced by
 $$
\theta_1\, d\theta_E^{(2)},\ \ 
\theta_2\, d\theta_E^{(2)},\ \ 
\theta_3\, d\theta_E^{(2)},\ \ 
\theta_4\, d\theta_E^{(2)}
\, .
$$
\vspace{0.5ex}

\noindent Here,
$\omega_{i,j}^{\curlywedgeup}:=\omega_i\curlywedge\omega_j=Q^{-e}\,\omega_i\wedge\omega_j$ and 
$\theta_{a,b,c}:=\theta_a\wedge\theta_b\wedge\theta_c$,
with $d\theta_E^{(2)}
=\sum_{I\in\tbinom{[4]}{2}}1\ot x_I\ot v_I$.
Note we chose the smallest possible values for the complementary function $f:\tbinom{[4]}{1}\to\tbinom{[4]}{2}$:
$$
f(\{1\})=\{2,3\},\qquad 
f(\{2\})=\{1,3\},\qquad
f(\{3\})=f(\{4\})=\{1,2\}\, .
$$
    }
\end{example}

\vspace{2.5ex}

\begin{remark}
{\em
When $r=1$,
 \cref{isfree} 
recovers the 
$S^G$-basis of $(S\ot\wedge V^*\ot V)^G$
from~\cite[Theorem~6.2]{HansonShepler2024}:
$$
\Big(\{\omega^{\curlywedgeup}_I\, \theta^{}_j:
I\subset [n], 1\leq j\leq n\}\setminus\{\omega_\ell\, \theta_\ell\}\Big)\cup \{d\theta_E\}
\qquad\text{for any }
\ell=1,\ldots,n\, .
$$
Indeed, we take complementary function
$f$ mapping to $\varnothing$ 
 when $k=0$,
$f$ arbitrary when $k=1$,
and $f$ the empty function when $k>1$.

Similarly, 
\cref{isfree} also gives 
the following $S^G$-basis of
$(S\ot\wedge^k V^*\ot \wedge^k V)^G$:
$$
\ \ \ \ 
\Big(\{\omega_I^{\curlywedgeup}\,\theta^{}_J:I,J\in\tbinom{[n]}{k}\}\setminus\{\omega_L^{\curlywedgeup}\,\theta^{}_L\}\Big)\cup\{d\theta_E^{(k)}\}
\quad\quad\text{for any } 
L\in\tbinom{[n]}{k}\, .
$$
}
\end{remark}

\vspace{0.5ex}

\subsection*{Jacobian criterion for the space of invariant mixed forms}
We now summarize the Jacobian criterion at play explicitly using \cref{isfree,detdivides}, also see~\cref{SumOfDeltas} and Broer and Chuai~\cite[Theorem~3]{BroerChuai}.
We write $\coef(\B)$ for the coefficient matrix of a set $\B$ of forms in some order with respect to some basis, so $\det\coef(\B)$ is well-defined up to a nonzero scalar in $\FF$. 

\vspace{1.5ex}

\begin{cor}
\label{JacobianCriterion}
For any set $\B$
of $\tbinom{n}{k}\tbinom{n}{r}$ homogeneous elements in $(S\ot \wedge^k V^*\ot \wedge ^r V)^G$, the following are equivalent:

\vspace{.5ex}

\begin{enumerate}[itemsep=1ex]
    \item $(S\ot \wedge^k V^*\ot \wedge^r V)^G$ is a free $S^G$-module
    with basis $\B$,
    \item 
    \rule{0ex}{3ex}
    $\B$ is $\F(S)$-independent
    and $\sum_{\eta\in\B}\deg \eta=\hat\Delta$,
    \item 
 $\det\coef(\B) \doteq Q^{\hat\Delta / |\A|}$,
\end{enumerate}

\vspace{1ex}

\noindent
where
$$
\hat\Delta
=
|\mathcal{A}|\
\Big(\tbinom{n-1}{k}\tbinom{n-1}{r-1}
-\tbinom{n-1}{k-1}\tbinom{n-1}{r}
+e
\tbinom{n}{k}\tbinom{n}{r}
-e 
\tbinom{n}{r-k}
\Big)
\, ,
$$
unless $e=1$, $k=0$, and $r=n$,
in which case
$\hat\Delta
=
\Delta_{G}(\wedge^n V)=
0$.
When these conditions hold, 
$$
\hat\Delta 
\ =\  
\Delta_G(\Wedge^k V^*\ot \wedge^r V)
\ =\ 
\sum_{H\in \A} 
\Delta_{G_H}(\Wedge^k V^*\ot \wedge^r V)
\, .
$$
\end{cor}

\vspace{0.5ex}

\section{Module of All Mixed Forms}
\label{ExplicitBasisSection}
We again fix a discriminant-duality group $G\subset\GL(V)$ for $V=\FF^n$ and $\characteristic\FF\neq 2$.
We describe here the structure of the $S^G$-module $(S\ot\wedge V^*\ot\wedge V)^G$ of all invariant
mixed forms.
We also provide 
a tensor product decomposition
and the structure of submodules of particular interest, including the algebra $(S\ot\wedge V)^G$ of derivation forms.
We fix again a choice of 
basic derivations
$\theta_1,\ldots,\theta_n$
and use the dual
basic $1$-forms $\omega_1,\ldots,\omega_n$ 
from \cref{Dual1-Forms}.

\subsection*{Explicit basis}
We give an explicit basis for the invariant
mixed forms as a free $S^G$-module across
all ranks
which arises from choosing the
smallest possible values for the
complementary functions in \cref{isfree} (see \cref{smallexample}).
For $I=\varnothing$, we take 
$\max(I)=0$ and
$\{1,2,\ldots,\max(I)\}=\varnothing$.
Recall the generalization $d\theta_E^{(k)}$ of the exterior derivative of the Euler derivation (see \cref{dthetaeK}).

\vspace{2ex}

\begin{corollary}
\label{particularbasis}
The algebra $(S\ot \wedge V^*\ot \wedge V)^G$ 
of invariant mixed forms is a free $S^G$-module.
If $G$ contains a diagonalizable reflection,
then a basis is 
$$
\big\{\omega^{\curlywedgeup}_I\, \theta^{}_J: 
I,J\subset[n], \{1,2,\ldots,\max(I)\}\not\subset J\big\}
\ \cup\
\big\{\theta_J\, d \theta_E^{(k)}:0\leq k\leq n, J\subset[n], k+|J|\leq n\big\}
\, .
$$
Otherwise, when all reflections in $G$ are nondiagonalizable,
a basis is as above
except with
$1\ot 1\ot \volv$
replacing 
$
Q\ot1\ot\volv\doteq\theta_1\wedge\cdots\wedge \theta_n
=\theta_{[n]}\, d\theta_E^{(0)}
$.
\end{corollary}
\begin{proof}
Fix $0\leq k,r\leq n$.
We apply \cref{isfree} to obtain an $S^G$-basis of $(S\ot \wedge^k V^*\ot \wedge ^r V)^G$ for a particular choice of complementary function $f:\tbinom{[n]}{r-k}\to\tbinom{[n]}{k}$. When $r<k$, $f$ is the empty function, whereas when $k\leq r$,
we choose each $f(I)$ to contain the $k$ smallest values not in $I$.

When $r<k$, the sets 
$\Omega^{k,r}_\Theta(f)$ and $\{\theta_J\, d\theta_E^{(k)}:J\in\tbinom{[n]}{r-k}\}$ are empty.
Hence, the basis is 
$\Omega^{k,r}_\Theta$,
which is the proposed basis in the statement intersected with
$S\ot \Wedge^k V^*\ot \Wedge^r V$.

Now assume $k\leq r$.
When
$e=1$, $k=0$, and $r=n$, we use \cref{isfree}
with
\cref{ExtremeCase}.
Suppose we are not in this case.
We claim 
$$
\Omega^{k,r}_\Theta(f)
=
\{\omega^{\curlywedgeup}_I\, \theta^{}_J:
I\in\tbinom{[n]}{k}, 
J\in\tbinom{[n]}{r}, \{1,2,\ldots, \max(I)\}\subset J\}.
$$
Let $\omega^{\curlywedgeup}_{f(I)}\, \theta^{}_{I\cup f(I)}\in \Omega^{k,r}_\Theta(f)$ be arbitrary
for $I\in\tbinom{[n]}{r-k}$.
For each $1\leq b\leq \max(f(I))$, notice that $b\notin I$ implies $b\in f(I)$,
else we contradict the choice of $f(I)$ with minimal values. 
Hence, $b\in I\cup f(I)$, showing one inclusion.
For the reverse inclusion, notice
that for a fixed $\omega^{\curlywedgeup}_I\, \theta^{}_J$ with $I\in\tbinom{[n]}{k}$, $J\in\tbinom{[n]}{r}$, 
and $\{1,2,\ldots, \max(I)\}\subset J$, 
we have $I\subset J$
so $J\setminus I\in \tbinom{[n]}{r-k}$.
Then for each $1\leq b\leq \max(I)$, $b\in I\cup (J\setminus I)=J$. 
So $f(J\setminus I)=I$ and 
$$
\omega^{\curlywedgeup}_I\,\theta^{}_J
=
\omega^{\curlywedgeup}_{f(J\setminus I)}
\, \theta^{}_{J\setminus I \cup f(J\setminus I)}\in \Omega^{k,r}_\Theta(f)
\, .
$$
The claim follows since $\big(\Omega^{k,r}_\Theta
\setminus
\Omega^{k,r}_\Theta(f)\big)
\cup 
\{\theta_J \, d\theta_E^{(k)}:J\in\tbinom{[n]}{r-k}\}$ 
is
$S\ot \Wedge^k V^* \ot \Wedge^r V$ intersected with the proposed basis.
\end{proof}

\vspace{1ex}

\subsection*{One reflecting hyperplane}
Note that if an indecomposable group fixes a single hyperplane $H$ in $V$ pointwise,
then
the transvection root space for $H$
must be maximal (see \cite[Section~2.8]{HansonShepler2024}),
and thus the group is discriminant-duality by \cref{TFAE-Disc-Duality}.
For $G=G_H$ 
fixing $H$ pointwise,
we may assume $H=\ker x_n$ for an $\FF$-basis $x_1,\ldots,x_n$ of $V^*$ dual to a basis $v_1,\ldots,v_n$ of $V$
so that a 
(reordered) choice of basic derivations
$\theta_1, \ldots, \theta_n$ and
basic $1$-forms
$\om_1,\ldots, \om_n$ is given by
\begin{equation}
\label{OneHyperplane}
\theta_i
=\begin{cases}
1\ot v_i  &\text{for } i<n\, , \\
\sum_{k=1}^n x_k\ot v_k &\text{for } i=n\, ,
\end{cases}
\qquad\text{and}\qquad
\omega_i=
\begin{cases}
x_n^e\ot x_i-x_i\,x_n^{e-1}\ot x_n &\text{for }i<n\, ,\\
x_n^{e-1}\ot x_n\, & \text{for }i=n\, .
\end{cases}
\end{equation}
\cref{particularbasis} 
gives an $S^G$-basis for $(S\ot\wedge V^*\ot \wedge V)^G$
in terms of these. 
Here $S^G$ is a polynomial algebra, 
see~\cite{Jacobians,Nakajima1979,LandweberStong1987}.

\vspace{1ex}

\subsection*{Special cases}
We consider
$S^G$-submodules of $(S\ot \wedge V^*\ot \wedge V)^G$
of particular interest.

\vspace{1ex}

First, the algebra of invariant differential forms,
    $(S\ot \wedge V^*)^G
    \cong
    (S\ot \wedge V^*\ot \wedge^0V)^G$, has $S^G$-basis $\{\omega_I^{\curlywedgeup}:I\subset[n]\}$
    by \cref{particularbasis},
    recovering
    Theorem~10 of~\cite{HartmannShepler} 
    (see also \cref{twistedwedging}):
\vspace{0.5ex}
$$
    (S\ot \wedge V^*)^G
    =
    \bigcurlywedge_{S^G}\{\omega_1,\ldots,\omega_n\}
    =
    S^G\text{-span}\{\omega_{i_1}\curlywedge\cdots\curlywedge\omega_{i_k}:1\leq i_1<\cdots<i_k\leq n\}\, .
$$
\vspace{.5ex}

Similarly, \cref{particularbasis} 
describes the $S^G$-module of invariant derivation forms,
$(S\ot \wedge V)^G\cong
(S\ot \wedge^0 V^*\ot \wedge V)^G
$,
as $d\theta_E^{(0)}=1\ot 1\ot 1$.
Compare with Proposition~3.10 of
Crabb~\cite{Crabb2005}.
Notice that
when all reflections are transvections, products of the $n$ basic
derivations do not generate $(S\otimes\wedge V)^G$ as an $S^G$-module
as they miss $1\ot \volv$.
We use 
$$
\bigwedge\nolimits_{S^G}
\{\theta_1, \ldots,\theta_n\}
=
S^G\text{-span}\{ \theta_{i_1}\wedge\cdots\wedge \theta_{i_r}: 1\leq i_1< \cdots < i_r \leq n\}
\, 
$$
with 
$
\bigwedge^r_{S^G}
\{\theta_1, \ldots,\theta_n\}
=\bigwedge_{S^G}\{\theta_1,\dots,\theta_n\}\cap(S\ot\wedge^rV)$ 
for a fixed $r$.

\begin{corollary}
\label{DerivationForms}
The space of invariant derivation forms is a free exterior algebra
over $S^G$ under the usual wedge product 
if and only if $G$ contains
a diagonalizable reflection,
in which case
\vspace{0.5ex}
$$
\hspace{-20ex}
(S\ot\wedge V)^G
\ = \ \bigwedge\nolimits_{S^G}\{\theta_1, \ldots, \theta_n\}
\, .
$$
When all reflections in $G$ are nondiagonalizable, 
$(S\ot\wedge V)^G$ 
is a free $S^G$-module with basis given by
$\{\theta_I:I\subsetneq[n]\}\cup\{1\ot \volv\}$:
\vspace{0.5ex}
$$
(S\ot\wedge V)^G
=
S^G\, \volv
\ \oplus\ 
\bigoplus_{0\leq r < n}
\
 \bigwedge^r\nolimits_{S^G}
 \{\theta_1,\ldots, \theta_n\}
\, .
 $$ 
\end{corollary}

\vspace{2ex}

For any $\FF G$-module $M$
and linear character $\chi$ of $G$, we write 
$$
M^G_{\chi}=\{m\in M:
g\ts m=\chi(g)m\text{ for all } g\in G\}
$$ for the semi-invariants
with respect to $\chi$.
In this section, we write $\det:=\detv$, the determinant character of $G$ acting on $V$.
Recall that
$\volv=v_1\wedge\cdots\wedge v_n$ 
is 
semi-invariant with respect to the $\det$-character,
whereas
$\volx=x_1\wedge\cdots\wedge x_n$ is semi-invariant with respect to the $(\det^{-1})$-character. 

We may also describe the $(\det^{-1})$-invariants
$$(S\ot \wedge V^*)^G_{{\det}^{-1}}
\cong (S\ot \wedge V^*\ot \wedge^n V)^G$$
using
\cref{particularbasis}
(or \cref{DerivationForms}),
recovering a case 
of~\cite[Proposition~4.9]{HansonShepler2024}.

\vspace{2ex}

\begin{corollary}
\label{skewdifferentialforms}
 The space
 $(S\ot \wedge V^*)^G_{{\det}^{-1}}$
 of $(\det^{-1})$-invariant differential forms
is a free $S^G$-module.
If $G$ contains a diagonalizable reflection, a basis is given by
$$
Q\ot 1
\quad\text{ and }\quad
Q^{1-e}\, 
\omega_I^{\curlywedgeup}
\qquad\text{ for nonempty }
I\subset[n]\, .
$$
Otherwise, when all reflections in $G$ are nondiagonalizable, 
a basis is the same, but with $1\ot 1$ replacing $Q\ot 1$.
\end{corollary}
\begin{proof}
Say $G$ contains a diagonalizable reflection.
Then the $\theta_J\,d\theta_E^{(k)}$
for $0\leq k\leq n$ and $J\in\tbinom{[n]}{n-k}$
constitute an $S^G$-basis of
$(S\ot\wedge V^*\ot \wedge^n V)^G$
by
\cref{particularbasis}.
For $k>0$, 
$$
\theta_J\,d\theta_E^{(k)}
\doteq
Q^{-e}\,
\theta_J
\sum_{I}
\omega_I^{\curlywedgeup}\,\theta^{}_I
\doteq
Q^{-e}\,\omega_{J^c}^{\curlywedgeup}\,\theta^{}_{[n]}
\doteq
Q^{1-e}\,\omega_{J^c}^{\curlywedgeup}\,\volv
$$
for the
sum over
all $I \in \tbinom{[n]}{k}$ with $J^c$ the complementary index,
as $\theta^{}_{[n]}\doteq Q\ot1\ot\volv$
and 
$d\theta_E^{(k)}
\doteq 
Q^{-e}\sum_{I}
\omega_I^{\curlywedgeup}\,\theta^{}_I$
(see \cref{ReplacementAllowingLaw}).
For $k=0$, 
$\theta_{[n]}\,d\theta_E^{(0)} \doteq  Q\ot 1\ot \volv$, and the first claim follows.
The second claim also follows from \cref{particularbasis}.

Alternatively, one might 
appeal to 
\cref{DerivationForms} directly:
One may verify that the canonical $\FF G$-module isomorphism
$
\Wedge^i V \cong \Wedge^{n-i}V^*\ot \Wedge^n V
$
implies that
$$
(S\ot \Wedge V)^G \cong 
(S\ot \Wedge V^*\ot \FF\, \volv)^G
\cong
(S\ot \Wedge V^*)_{\det^{-1}}^G
$$
under a map taking each $\theta_I$
to $Q^{1-e}\,\omega_{I^c}^{\curlywedgeup}$ 
for $I\neq [n]$ and taking $\theta_{[n]}$
to $Q\ot 1$.
(Consider minor determinants of the coefficient matrices in \cref{dualforms}.)    
    \end{proof}

\vspace{1ex}

\cref{particularbasis} (or \cref{twistedwedging})
also describes the $\det$-invariants
$$
(S\ot \wedge V)^G_{\det}\cong (S\ot\wedge^n V^*\ot \wedge V)^G
$$
via arguments similar to those 
in the proof of \cref{skewdifferentialforms}.

\vspace{2ex}

 \begin{corollary}   
 \label{skewDerivationForms}
 The space $(S\ot \wedge V)^G_{\det}$
 of $\det$-invariant derivation forms   
    is a free $S^G$-module with basis
$$
1\ot\volv
\quad\text{ and }\quad
Q^{e-1}\,\theta_J
\qquad\text{ for }
J\subsetneq[n]
\, .
$$
    \end{corollary}

\vspace{1ex}

\subsection*{Tensor product decomposition}
\cref{particularbasis} implies a decomposition
of invariant mixed forms
of fixed exterior ranks $k$ and $r$ 
with $r<k$.
In the next corollary, we adopt the usual
grading on the tensor product over $S^G$ of graded $S^G$-modules,
i.e., $\deg(a\ot b)=\deg(a) + \deg (b)$.

\vspace{2ex}

\begin{corollary}
\label{SplitAsTensor}
When  $0\leq r <  k \leq n$,
$$
(S\ot\wedge^k V^*\ot\wedge^r V)^G
\ \cong\ 
    (S\ot\wedge^k V^*)^G\ \ot_{S^G}\ 
    (S\ot\wedge^r V)^G 
$$
as graded $S^G$-modules 
via the map 
$$
\omega_I^{\curlywedgeup}\,\theta_J
\ \mapsto \ 
\omega_I^{\curlywedgeup}\ot \theta_J\, 
\quad\text{ for }
I\in\tbinom{[n]}{k},\ 
J\in\tbinom{[n]}{r}
\, .
    $$
\end{corollary}
\begin{proof}
Since $k>r$, \cref{particularbasis} gives the $S^G$-basis
$
\{
\omega_I^{\curlywedgeup}\,\theta^{}_J:
I\in\tbinom{[n]}{k},\
J\in\tbinom{[n]}{r}
\}
$
of the left-hand side.
By \cref{DerivationForms} and~\cite{HartmannShepler}
(see \cref{twistedwedging}), the right-hand side has
$S^G$-basis
$
\{
\omega_I^{\curlywedgeup}\ot\theta_J:
I\in\tbinom{[n]}{k},\
J\in\tbinom{[n]}{r}
\}
$.
Thus the indicated map is an $S^G$-module isomorphism
which
preserves polynomial degree.
\end{proof}

\vspace{1ex}

\begin{remark}
{\em
The decomposition in \cref{SplitAsTensor} 
may fail when $k\leq r$, although 
 $$(S\ot\wedge^k V^*\ot\wedge^r V)^G
=
 (S\ot\wedge^{r-k} V)^G\ 
 (S\ot\wedge^k V^*\ot\wedge^k V)^G
 \qquad\text{ for } k\leq r
 $$
 by
\cref{particularbasis},
where the product on the right is taken in 
$(S\ot\wedge V^*\ot\wedge V)^G$.
}
\end{remark}

\vspace{0.5ex}

\subsection*{Easy spanning set}

We set 
$$
\Omega_\Theta
\ = \bigcup_{0\leq k,r\leq n}\Omega^{k,r}_\Theta
\ =\{\omega_I^{\curlywedgeup}\,\theta^{}_J:I,J\subset[n]\}\quad\subset\
(S\ot \wedge V^*\ot \wedge V)^G
$$
and note that
$(S\ot \wedge V^*\ot \wedge V)^G$ is a left
module over the ring given by 
$S^G\text{-span }\Omega_\Theta$.
We use \cref{particularbasis} to extend the easy spanning set of
$(S\ot \wedge V^*\ot V)^G$ in~\cite[Corollary~6.7]{HansonShepler2024}
to all mixed forms.
Recall that $d\theta_E^{(0)}=1\ot 1\ot 1$.

\vspace{2ex}

\begin{corollary}
\label{SpanningSet}
Let $G\subset \GL(V)$
be a discriminant-duality group 
containing a diagonalizable reflection.
Then
$$
(S\ot \wedge V^*\ot \wedge V)^G
=
S^G\text{-span}
\big(\Omega_\Theta\cup \Omega_\Theta\, d\theta_E^{(1)}\cup\cdots \cup \, \Omega_\Theta \,d\theta_E^{(n)}\big)
\, .
$$
\end{corollary}

\vspace{2ex}

Note that 
$d\theta_E^{(1)}, \ldots, d\theta_E^{(n)}$
are not independent over 
the ring
$S^G\text{-span } \Omega_\Theta$.
For example, for $n\geq 2$,
$$
\big(\sum_i\omega_i\,\theta_i\big)\, 
d\theta_E
\doteq
(Q^e\,d\theta_E)\,
d\theta_E
=
Q^e\,(d\theta_E)^2
\doteq
Q^e\,d\theta_E^{(2)}
$$
since $Q^e\,d\theta_E\doteq \sum_i\omega_i\,\theta_i$
(see \cref{ReplacementAllowingLaw})
and 
$ d\theta_E^{(2)}=\frac{1}{2}(d\theta_E)^2$
as $\characteristic \FF \neq 2$.

\vspace{2.5ex}

\begin{remark}\emph{
If $G\subset \GL(V)$
contains a diagonalizable reflection
and $\characteristic \FF>n$,
then
\cref{SpanningSet}
implies that
$$
(S\ot \wedge V^*\ot \wedge V)^G
$$ 
is generated as an algebra
by $d\theta_E$
and $S^G\text{-span } \Omega_\Theta$
since
$$
(d\theta_E^{(1)})^k = 
(d\theta_E)^k = 
k! \, d\theta_E^{(k)}
\qquad\text{ for }
1\leq k \leq n
\, .
$$
}
\end{remark}

\vspace{2ex}

\section{Hilbert Series}
\label{HilbertSeriesSection}
We again fix a discriminant-duality group $G\subset\GL(V)$ for $V=\FF^n$ and $\characteristic\FF\neq 2$
with exponents $m_1,\ldots, m_n$
and coexponents $m_1^*, \ldots, m_n^*$.
We describe the Hilbert series
of the trigraded vector space
of invariant mixed forms.
Recall $S^i$ the vector space
spanned by homogeneous
polynomials of degree $i$.
We use the
Hilbert variables
 $\philb$ to indicate polynomial degree,
 $\zhilb$ to indicate exterior rank in $\Wedge V^*$,
 and $\shilb$ to indicate exterior rank
 in $\Wedge V$:
 $$
\Hilb\big((S\ot \wedge V^*\ot \wedge V)^G,
\philb, \zhilb, \shilb \big)
=
\sum_{i,k,r\geq 0 }
\dim_{\FF}  
\big((S^i\ot \wedge^k V^*\ot \wedge^r V)^G\big)
\ \philb^i\, \zhilb^k\, \shilb^r
\, .
$$
We give this Hilbert series in terms of the series
for the invariant polynomials
$$\Hilb(S^G,\philb)
=
\sum_{i\geq 0 }
\dim_{\FF}  
\big((S^i)^G\big)
\ \philb^i
=
\Hilb\big((S\ot \wedge V^*\ot \wedge V)^G,
\philb, 0, 0
\big)
\, .
$$
Note that for $W$
a Coxeter or complex reflection group, 
$$
\Hilb(S^W,\philb)
\ =\ 
\prod_{i=1}^n \frac{1}{1-\philb^{m_i+1}}
\, ,
$$
but this may not  describe
$\Hilb(S^G,\philb)$ 
for the discriminant-duality group $G$,
as $S^G$ may not be generated
by polynomials of degree $m_i+1$.

\vspace{2ex}

We require the Hilbert series for the invariant differential forms
and consider the series for the invariant derivation
forms for completeness:
$$
\begin{aligned}
\Hilb\big((S\ot \wedge V^*)^G,
\philb, \zhilb \big)
&=
\sum_{i,k\geq 0 }
\dim_{\FF}  
\big((S^i\ot \wedge^k V^*)^G\big)
\ \philb^i\, \zhilb^k
=
\Hilb\big((S\ot \wedge V^*\ot \wedge V)^G,
\philb, \zhilb, 0
\big)
\, ,
\\
\Hilb\big((S\ot \wedge V\, )^G,
\philb, \shilb \big)
&=
\sum_{i,r\geq 0 }
\,
\dim_{\FF}  
\big((S^i\ot \wedge^r V\,)^G\big)
\ \, \philb^i\, \shilb^r
=
\, \Hilb\big((S\ot \wedge V^*\ot \wedge V)^G,
\philb, 0, \shilb
\big)
\, .
\end{aligned}
$$
Recall that the exponents $m_i$ and coexponents $m_i^*$ add in pairs to the analog of the Coxeter number
$h=e\, |\A|$, for 
$e$ the maximal order of
a diagonalizable reflection in $G$ if one exists
and $e=1$ otherwise.
Also note 
that the case $e=n=1$ cannot arise
as $G$ is nontrivial.
The Hilbert series for invariant differential forms was computed in the proof of~\cite[Corollary~6.8]{HansonShepler2024}
and follows directly from the $S^G$-basis provided in \cite{HartmannShepler},
whereas the Hilbert series for the invariant derivation forms follows from \cref{DerivationForms}:

\vspace{2ex}

\begin{prop}
\label{DifferentialFormsHilbSeries}
The Hilbert series for the invariant differential forms is
$$
\Hilb\big((S\ot \wedge V^*)^G,
\philb, \zhilb \big)
=
\Hilb(S^G,\philb)\cdot\Big(1-\philb^h+\philb^h
\prod_{i=1}^n(1+\philb^{-m_i^*}\, \zhilb)\Big)
\, .
\hspace{.78ex}
$$
The Hilbert series for the invariant derivation
forms is
$$
\Hilb\big((S\ot \wedge V)^G,
\philb, \shilb \big)
\hspace{1.13ex}
=
\Hilb(S^G,\philb)\cdot\prod_{i=1}^n(1+\philb^{m_i^*}\,\shilb)
\hspace{17.3ex}
$$
when $G$ contains a diagonalizable reflection, and otherwise is
$$
\Hilb\big((S\ot \wedge V)^G,
\philb, \shilb \big)
\hspace{1.13ex}
=
\Hilb(S^G,\philb)\cdot\Big(\prod_{i=1}^n(1+\philb^{m_i^*}\,\shilb)+(1-\philb^h)\,\shilb^n\Big)
\, .
$$
\end{prop}

\vspace{2ex}

We use the Hilbert series of invariant differential forms
to determine the series for
invariant mixed forms:

\vspace{2ex}

\begin{corollary}
\label{HilbertSeries}
The Hilbert series for the invariant mixed forms,
$(S\ot\wedge V^*\ot \wedge V)^G$, 
is the product of $\Hilb(S^G,\philb)$ 
and
$$
f:=\Big(\philb^{h}
\prod_{i=1}^n(1+\philb^{-m_i^*}\zhilb)
\
+
\mfrac{1-\philb^{h}}{1- \zhilb\, \shilb}
\ 
\Big)\prod_{i=1}^n
(1+ \philb^{m_i^*}\, \shilb)
-
\mfrac{(\zhilb\, \shilb)^{n+1}
\, (1-\philb^{h})}{1- \zhilb\, \shilb}
\prod_{i=1}^n
(1 + \philb^{m_i^*}\zhilb^{-1})
$$
if $G$ contains a diagonalizable reflection,
and otherwise is $\Hilb(S^G,\philb)\, (f+(1-\philb^h)\,\shilb^n)$.
\end{corollary}
\begin{proof}
We fix a choice of 
basic derivations
$\theta_1,\ldots,\theta_n$
with dual
basic $1$-forms $\omega_1,\ldots,\omega_n$ 
from \cref{Dual1-Forms} and
consider the following subspaces of $(S\ot \wedge V^*\ot \wedge V)^G$:
$$
\begin{aligned}
    A&=\FF\text{-span}\big\{\omega_I^{\curlywedgeup}\, \theta^{}_J:I,J\subset[n]\big\}\, ,
    \\
    B&=
    \FF\text{-span}\big\{\omega_I^{\curlywedgeup}\, \theta^{}_J:I,J\subset[n], \, \{1,2,\ldots, \max(I)\}\subset J\big\}\, ,
    \\
    C&=\FF\text{-span}\big\{\theta_J\, d\theta_E^{(k)}:0\leq k\leq n, \,J\subset[n], k+|J|\leq n\big\}
    \, .
\end{aligned}
$$
Recall for $I=\varnothing$, we take $\{1,2,\ldots,\max(I)\}$ to be the empty set. 
By \cref{particularbasis},
if $G$ contains a diagonalizable reflection
(so $e\neq 1$), then
$$
\dfrac{\Hilb((S\ot \wedge V^*\ot \wedge V)^G, \philb,\zhilb,\shilb)}
{\rule{0ex}{2ex}
\Hilb(S^G,\philb)} 
=
\Hilb(A,\philb,\zhilb, \shilb)-\Hilb(B,\philb,\zhilb, \shilb)+\Hilb(C,\philb,\zhilb, \shilb)\, .
$$
And if 
all reflections in $G$ are nondiagonalizable
 (so $e=1$),
then
$$
\dfrac{\Hilb((S\ot \wedge V^*\ot \wedge V)^G, \philb,\zhilb,\shilb)}
{\rule{0ex}{2ex}
\Hilb(S^G,\philb)} 
=\Hilb(A,\philb,\zhilb, \shilb)-\Hilb(B,\philb,\zhilb, \shilb)+\Hilb(C,\philb,\zhilb, \shilb)
+(1-\philb^{h})\, \shilb^n\, 
\, 
$$
since $1\ot 1\ot \volv$
of degree $0$ 
replaces 
$\theta_{[n]} \, d\theta_E^{(0)}
=\theta_1\wedge\cdots\wedge \theta_n$
of degree $h=e|\A|=|\A|$.

We first express the Hilbert series of $A$
 using
$$
\begin{aligned}
A_1 = \FF\text{-span} \{ \omega_I^{\curlywedgeup}: I\subset [n] \}
\qquad\text{and}
\qquad
A_2 = \FF\text{-span} \{ \theta_J: J\subset [n] \}
\, .
\end{aligned}
$$
We use \cref{DifferentialFormsHilbSeries}  and
 $\deg\theta_j=m_j^*$ to compute the Hilbert series of $A_1$ and $A_2$:
$$
\begin{aligned}
\Hilb(A,\philb,\zhilb,\shilb)&=
\Hilb(A_1,\philb,\zhilb,1)\ \cdot\
\Hilb(A_2,\philb,1,\shilb)
\\
&=\Big(1-\philb^h+\philb^h
\prod_{i=1}^n(1+\philb^{-m_i^*}\, \zhilb)\Big)
\ 
\prod_{i=1}^n(1+\philb^{m_i^*}\, \shilb)\, .
\end{aligned}
$$

Next, we compute the Hilbert series of $C$
by partitioning $C$ according to $|J|$.
Notice that
the form $\theta_J\, d\theta_E^{(k)}\in C$ with $J=\{j_1,\ldots,j_{\ell}\}$
contributes $\philb^{m_{j_1}^*+\cdots+m_{j_{\ell}}^*}\,\zhilb^k\,\shilb^{k+\ell}$
to the Hilbert series.
So $\Hilb(C, \philb,\zhilb,\shilb)$ is 
$$
\begin{aligned}
\sum_{k=0}^n\zhilb^k\, \shilb^k & +
\sum_{1\leq j\leq n}\sum_{k=0}^{n-1}\philb^{m_j^*}\, \zhilb^k\, \shilb^{k+1}
+
\sum_{1\leq j_1<j_2 \leq n}\sum_{k=0}^{n-2}
\philb^{{m_{j_1}^*}+m_{j_2}^*}\,\zhilb^k\, \shilb^{k+2}
\\
&
+
\cdots
+
\sum_{1\leq j_1<\cdots<j_{n-1}\leq n}\sum_{k=0}^1\philb^{m_{j_1}^*+\cdots+m_{j_{n-1}}^*}\,\zhilb^{k}\,\shilb^{k+n-1}
+ \philb^{m_1^*+\cdots+m_n^*}\,\zhilb^0\,\shilb^n
\, .
\end{aligned}
$$
For $\ell$-th
elementary symmetric functions $\sigma_{\ell}=\sigma_\ell(\philb^{m_1^*}, \ldots, \philb^{m_n^*})$
with $\sigma_0=1$,
a computation confirms that
$$
\sum_{\ell=0}^{n} \sum_{k=0}^{n-\ell} \sigma_\ell\, \zhilb^k\, \shilb^{k+\ell}
=
\sum_{\ell=0}^{n} \sigma_\ell\, \shilb^{\ell}
\Big(\mfrac{1-(\zhilb\,\shilb)^{n-\ell+1}}{1-\zhilb\,\shilb}
\Big)
=
\mfrac{
\rule[-1ex]{0ex}{1ex}
\sum_{\ell=0}^{n}
\sigma_\ell\, \shilb^\ell 
- (\zhilb\,\shilb)^{n+1}
\sum_{\ell=0}^{n} \sigma_\ell\, \zhilb^{-\ell}}
{1-\zhilb\,\shilb}
\, .
$$
So
$$
\Hilb(C, \philb, \zhilb, \shilb)
=
\frac{1}{1-\zhilb\,\shilb}\Big(
\prod_{i=1}^n
(1+ \philb^{m_i^*}\, \shilb)
-
(\zhilb\, \shilb)^{n+1}
\prod_{i=1}^n
(1 + \philb^{m_i^*}\,\zhilb^{-1})\Big)\, .
$$

Finally, we turn to $B$.
Note that the $\omega_I^{\curlywedgeup}\,\theta^{}_J$ with $I=\varnothing$ in $B$ are equal to the $\theta_J\,d\theta_E^{(k)}$ in $C$ with $k=0$. 
The other elements of $B$ and $C$ are in bijection
via 
the replacements
afforded by \cref{ReplacementAllowingLaw},
with each element in $B$ 
of degree exactly $h=e|\A|$ greater
than its corresponding element in $C$.
Therefore,
$$
\Hilb(B,\philb,\zhilb,\shilb)=\philb^{h}\,\Hilb(C,\philb,\zhilb,\shilb)
+(1-\philb^{h})\prod_{i=1}^n(1+\philb^{m_i^*}\,\shilb)\, .$$
Thus
$\Hilb(A,\philb,\zhilb, \shilb)-\Hilb(B,\philb,\zhilb, \shilb)+\Hilb(C,\philb,\zhilb, \shilb)$
 is 
$$
\begin{aligned}
& \Big(1-\philb^{h}
+\philb^{h} 
\prod_{i=1}^n(1+\philb^{-m_i^*}\zhilb)\Big)\prod_{i=1}^n(1+\philb^{m_i^*}\, \shilb)
\\
&\quad
+
\mfrac{1-\philb^{h}}{1- \zhilb\, \shilb}
\ 
\Big(\prod_{i=1}^n
(1+ \philb^{m_i^*}\, \shilb)
-
(\zhilb\, \shilb)^{n+1}
\prod_{i=1}^n
(1 + \philb^{m_i^*}\,\zhilb^{-1})\Big)
-
(1-\philb^{h})\prod_{i=1}^n(1+\philb^{m_i^*}\,\shilb)\,,
\end{aligned}
$$
and the statement follows after some regrouping.
\end{proof}

\vspace{1ex}

To express this Hilbert series more succinctly, set
\begin{equation}
\label{ProductFormulas}
E_-(u)
=
\prod_{i=1}^n(1+\philb^{-m_i^*}u)
\qquad\text{ and }\qquad
E_+(u)=\prod_{i=1}^n(1+\philb^{m_i^*}u)
\, .
\end{equation}

\vspace{1ex}

\begin{cor}
\label{HilbertSeriesRewritten}
The Hilbert series
$\Hilb\big((S\ot\wedge V^*\ot \wedge V)^G, \philb,\zhilb,\shilb\big)$
divided by
$\Hilb(S^G,\philb)
$
is
$$
\hspace{-13ex}
\philb^h\, E_-(\zhilb)\,E_+(\shilb)
+
\frac{1-\philb^h}{1-\zhilb\,\shilb}
\bigl(E_+(\shilb)-(\zhilb\,\shilb)^{n+1}E_
+(\zhilb^{-1})\bigr)
\, 
$$
if $G$ contains a diagonalizable reflection
and
is
$$
\philb^h\, E_-(\zhilb)\,E_+(\shilb)+\frac{1-\philb^h}{1-\zhilb\,\shilb}\bigl(E_+(\shilb)-(\zhilb\,\shilb)^{n+1}E_+(\zhilb^{-1})\bigr)
+(1-\philb^h)\,\shilb^n
\, 
$$
if $G$
contains only nondiagonalizable reflections.
\end{cor}

\vspace{1.5ex}

\subsection*{Multiplicity/covariant space}
We take the coefficient of
$\shilb^r$ in \cref{HilbertSeries}
to find $$\Hilb\big((S\ot \wedge V^*\ot \wedge^r V)^G,
\philb, \zhilb\big) = 
\sum_{i,k\geq 0}
\dim_{\FF}  
\big((S^i\ot \wedge^k V^*\ot \wedge^r V)^G\big)
\ \philb^i\, \zhilb^k
\, .
$$
Let $\sigma_i$ be the $i$-th 
elementary symmetric
function 
in $n$ variables
with $\sigma_0=1$.
For the case when $r=n$ and
$G$ contains no diagonalizable reflections, 
$(S\ot \wedge V^*\ot \wedge^n V)^G
\cong
(S\ot \wedge V^*)^G$, see \cref{extremecaseAGAIN},
and the series is given in
\cref{DifferentialFormsHilbSeries}.
\vspace{2ex}

\begin{cor}
\label{qKirkmanNumber}
For $0\leq r \leq n$,
$$
\Hilb\big((S\ot \wedge V^*\ot \wedge^r V)^G,\philb,\zhilb\big)
\ =\ 
\Hilb(S^G,\philb)\cdot\Big(\philb^{h}\, \sigma_{r}
\prod_{i=1}^n(1+ \philb^{-m_i^*}\,\zhilb)
+
(1-\philb^{h})
\sum_{i=0}^{r}\sigma_{r-i}\, \zhilb^i\Big)\, ,
\, 
$$
for $\sigma_i=
\sigma_i(\philb^{m_1^*}, \ldots, \philb^{m_n^*})$,
unless $G$ contains no diagonalizable reflections and $r=n$, 
in which case
$(S\ot \wedge V^*\ot \wedge^n V)^G
\cong
(S\ot \wedge V^*)^G$ with Hilbert series
$$
\Hilb(S^G,\philb)\cdot\Big(
1-\philb^{h}+\philb^h
\prod_{i=1}^n(1+\philb^{-m_i^*}\, \zhilb)
\Big)
\, .
$$
\end{cor}

\vspace{1.5ex}

\begin{remark}\emph{
When $r=1$, \cref{qKirkmanNumber} recovers the Hilbert series in~\cite[Corollary~6.8]{HansonShepler2024}.
}
\end{remark}

\begin{remark}
\label{extremecaseAGAIN}
\emph{
When $r=n$ and
 $G$ contains no diagonalizable reflections, the invariant mixed forms
 are 
$(S\ot \wedge V^*\ot \wedge^n V)^G
=
(S\ot \wedge V^*)^G\cdot (1\ot 1\ot \volv)
$, 
as $\volv$ is invariant (here $e=1$),
see~\cite{HartmannShepler}
and \cref{ExtremeCase}.
In that case, the Hilbert series may also be written
(via duality)
as 
$$
\Hilb\big((S\ot \wedge V^*\ot\wedge^n V)^G,\philb,\zhilb\big)
\ =\ 
\Hilb(S^G,\philb)\cdot\Big(
1-\philb^{h}+\philb^h
\prod_{i=1}^n(1+\philb^{m_i-h}\, \zhilb)
\Big)
\, .
$$
}
\end{remark}

\vspace{1.5ex}

\subsection*{Hilbert Catalan and Kirkman-type series}
Motivated by Hilbert series realizations of the $\philb$-Catalan and $\philb$-Kirkman numbers for some complex reflection groups, we consider analogous specializations for discriminant-duality reflection groups
(see~\cite{ParkingSpaces, Rhoades2014, BerestEtingofGinzburg2003}).
Unlike their classical counterparts, the resulting series need not be polynomials, but they provide natural graded invariant-theoretic analogs.

\vspace{2ex}

\begin{definition}
\label{KirkmanDef}
\emph{
For any reflection group $W\subset \GL(V)$
with Coxeter number (or analog) $h=h(W)$,
define the {\em Hilbert $\philb$-Catalan-type series} and the {\em Hilbert $\philb$-Kirkman-type series},
respectively, by
\vspace{1ex}
$$
\begin{aligned}
\Cat(W,\philb)
\ &=\ \Hilb( (S\ot \wedge V^*)^W, \philb,\zhilb)
\big|_{\zhilb=-\philb^{h+1}}
\qquad\qquad\qquad\text{ and }
\\
\Kirk(W,r,\philb)
\ &=\ \Hilb( (S\ot \wedge V^*\ot \wedge^r V)^W, \philb,\zhilb)
\big|_{\zhilb=-\philb^{h+1}}
\ 
\end{aligned}
$$
\vspace{1ex}
for $0\leq r \leq n$,
so $\Cat(W,\philb)= \Kirk(W,0, \philb)$.
}
\end{definition}

\vspace{2ex}

For $W$ an irreducible Coxeter 
or well-generated complex reflection group
with basic invariants $f_1, \ldots, f_n$
homogeneous of degrees $d_1\leq  \cdots\leq d_n=h$,
$$
\Cat(W,\philb)
\ =\ 
\Hilb(S^W, \philb)
\prod_{i=1}^n
(1-\philb^{h+m_i+1})
\ =\ 
\prod_{i=1}^n
\frac{1-\philb^{h+d_i}}{1-\philb^{d_i}}
\, ,
$$
which agrees with the 
traditional $\philb$-Catalan number.

Likewise, for $W$ an irreducible Coxeter group, 
$\Kirk(W,r,\philb)$
is the graded multiplicity of  $\wedge^r V$ in the graded parking
space.
In crystallographic type, i.e., when $W$ is a Weyl group, the underlying $W$-module of the parking space is isomorphic
to the permutation representation on $Q/(1+h)Q$, where $Q$ is
the root lattice.
See Armstrong, Reiner, and Rhoades~\cite[Equation~9.3]{ParkingSpaces}
and~\cite[Equation~2.12, Section~10]{ReinerSheplerSommers}.
For
explicit combinatorial expressions
for these $\philb$-Kirkman numbers
for coincidental reflection groups,
see~\cite[Theorem~1.1 and
Equation~10.1]{ReinerSheplerSommers}.

We return to our fixed discriminant-duality group $G\subset \GL(V)$. We do not expect the $\philb$-Catalan and $\philb$-Kirkman series to carry the same Catalan--Coxeter
phenomena displayed by well-generated reflection groups
without some correction
since taking $G$-invariants is not an exact functor in general.
Nevertheless, we record these series
of \cref{KirkmanDef}
using 
\cref{qKirkmanNumber}
and \cref{extremecaseAGAIN} 
(see~\cite[Remark~4.7]{HansonShepler2024}).
Recall that $\sigma_i$ is the $i$-th 
elementary symmetric
function 
in $n$ variables 
with $\sigma_0=1$
and that $m_i=h-m_i^*=e|\A|-m_i^*$
by duality.

\vspace{2ex}

\begin{corollary}
\label{CatalanNumber}
For $0\leq r \leq n$,
$$
\begin{aligned}
&\Cat(G,{\philb})
 &&=\ \ 
 \Hilb(S^G,\philb)\cdot
 \big(1-\philb^{h}+\philb^{h}\prod_{i=1}^n(1-\philb^{m_i+1})\big)
\, 
\qquad\text{ and }
\\
&\Kirk(G,r,\philb)
 &&=\ \ 
\Hilb(S^G,\philb)\cdot
\big(
\philb^h\ \sigma_r\ 
\prod_{i=1}^n(1-\philb^{m_i+1})
+(1-\philb^h)
\ \sum_{i=0}^r(-\philb^{h+1})^i\ \sigma_{r-i}
\big)
\, ,
\end{aligned}
$$
for 
$\sigma_i=\sigma_i(\philb^{m_1^*},\ldots,\philb^{m_n^*})
=
\philb^{hi}\,
\sigma_i(\philb^{-m_1}, \ldots, \philb^{-m_n})$,
unless $G$ contains no diagonalizable reflections
and $r=n$, in which case
$\Kirk(G,n,\philb)=\Cat(G,\philb)$.
\end{corollary}

\vspace{2ex}

\begin{remark}
{\em
For $0\leq r \leq n$,
$$
\begin{aligned}
\Kirk(G,r,\philb)
\ =\ 
\Cat(G,\philb)\, \sigma_r
+\Hilb(S^G,\philb)\ (1-\philb^h)
\sum_{i=1}^r\ (-\philb^{h+1})^i\ \sigma_{r-i}
\, ,
\end{aligned}
$$
for $\sigma_i=\sigma_i(\philb^{m_1^*},\ldots,\philb^{m_n^*})$,
unless $G$ contains no diagonalizable reflections
and $r=n$, in which case
$\Kirk(G,n,\philb)=\Cat(G,\philb)$
(see~\cref{extremecaseAGAIN}).
}
\end{remark}

\vspace{2ex}

We summarize our results for the $n=1$ case.

\vspace{1.5ex}

\begin{example}
\label{n=1Case}
\emph{
Fix a basis $v$ of $V=\FF$ and dual basis $x$ of $V^*$.
Every nontrivial finite subgroup $G\subset \GL(V)
\cong \FF^{\times}$
is cyclic and 
generated by a diagonalizable reflection
with $S^G=\FF[x^e]$
for $1\neq e=|G|\in \FF^{\times}$
and $|\A|=1$,
and 
$$
(S\ot \Wedge V^* \ot \Wedge V)^G
=
S^G\text{-span}\{1\ot 1\ot 1, \,\theta,\,\omega,\,
d\theta_E\}
$$
where $\theta=x\ot 1 \ot v$,
$\omega= x^{\ts e-1}\ot x\ot 1$, 
and
$d\theta_E= 1\ot x\ot v$.
Thus $G$ is discriminant-duality with $h=e$, and
$$
\Hilb\big((S\ot \wedge V^*\ot \wedge V)^G,
\philb, \zhilb, \shilb\big)
\ =\ 
\frac{1+\philb^{e-1}\zhilb+\philb\shilb+\zhilb \shilb}{1-\philb^e}
\, ,
$$
with
$$
\begin{aligned}
\Cat(G,\philb)=\Kirk(G,0,\philb)
&=
\frac{\ 1-\philb^{\ts 2e}}{1-\philb^{\ts e}}=1+\philb^{\ts e}
\quad \text{ and }
\quad
\Kirk(G,1,\philb)
= 
\frac{\ \ \, \philb-\philb^{\ts e+1}}{1-\philb^{\ts e}}=\philb
\, .
\end{aligned}
$$
This agrees with
the traditional Kirkman and Catalan numbers 
for cyclic complex reflection groups,
see~\cite[Section~10]{ReinerSheplerSommers}.
In particular for $e=2$, we recover the
corresponding polynomials for the rank-one Coxeter groups
as considered by
Armstrong, Reiner, and Rhoades~\cite{ParkingSpaces}.
Here, since $|G|$ is invertible in $\FF$, taking $G$-invariants is an exact functor, so our Catalan-type series coincides with the Hilbert series of invariants in the graded parking space $S/(x^{e+1})$, see \cite{LewisReinerStanton2017}.
}
\end{example}

\vspace{2ex}

\section{General Linear Groups and
Special Linear Groups over Finite Fields}
\label{GL}

We now consider general linear groups
and special linear groups
over finite fields.
Analogs of classical results for Coxeter and complex reflection groups have been investigated for finite general linear groups by Lewis, Reiner, and Stanton \cite{LewisReinerStanton2017}, 
who use invariants of polynomial rings modulo Frobenius powers, and by Lewis \cite{Lewis2024}, who studies reflection factorizations and generation by reflections.

Let
$\FF=\FF_{\qqq}$, a field of odd order $\qqq$.
Investigations of the invariant theory
of the groups $G=\SL_n(\FF_\qqq)$ and 
$G=\GL_n(\FF_\qqq)$ 
date back to Dickson~\cite{Dickson1911}.
M\`ui~\cite{Mui1975} and
Crabb~\cite{Crabb2005}
describe the invariant
differential forms
$(S(V^*)\ot \wedge V^*)^G$ 
and the invariant derivation forms
$(S(V^*)\ot \wedge V)^G$.
Note that these groups are closed under
inverse transpose, so we 
may identify these forms with
$(S(V)\ot\wedge V)^G$
and
$(S(V)\ot \wedge V^*)^G$,
respectively.
Here we consider the invariant mixed forms
$$
(S(V^*)\ot \Wedge V^*\ot \Wedge V)^G
\, .
$$

We fix a nontrivial group $G$ with
$\SL_n(\FF_\qqq)\subset G \subset \GL_n(\FF_\qqq)$
and set $e$ to be its index over $\SL_n(\FF_\qqq)$:
$$e=[G:\SL_n(\FF_\qqq)]
\, .
$$
Then $G$ is generated by reflections,
in fact, by the transvections in $\SL_n(\FF_\qqq)$
together with a diagonalizable reflection of 
maximal order $e$ when $e>1$.
Here, $e$ is the order of the image of 
the character
$\det: G \rightarrow \FF^{\times}$
of $G$ acting on $V$.
For the $n=1$ case, see \cref{n=1Case}.
We recall a few facts from~\cite{HartmannShepler} and~\cite{HansonShepler2024}
before considering the invariant
mixed forms.

\vspace{2ex}

\subsection*{Reflection arrangement,
basic invariants and forms}
The reflecting hyperplane arrangement $\A$ of $G$
comprises every hyperplane in $V=\FF_\qqq^{\ts n}$,
and so for $Q=\prod_{ H \in \A} \ell_H$
with $\ell_H$ in $V^*$ defining the hyperplane $H$,
$$
|\A| = \deg Q = \frac{{\qqq}^n-1}{{\qqq}-1}
=1+{\qqq}+{\qqq}^2+\cdots+ {\qqq}^{n-1}=
[n]_{\qqq}
\, .
$$
The ring of invariant polynomials $S^G$
is itself a polynomial ring generated by 
$Q^{\ts e}$ and the Dickson invariants $D_{n,1},\ldots,D_{n,n-1}$
(see~\cite{Dickson1911})
in degrees
$$
\ e\, [n]_{\qqq},\ 
{\qqq}^n-{\qqq},\  {\qqq}^n-{\qqq}^2,\ \ldots,\ 
{\qqq}^n-{\qqq}^{n-1}\, ,
$$
and the space of invariant
derivations,
$(S\ot V)^G$, is free over $S^G$
with basis
$\theta_1, \ldots, \theta_n$, 
where 
\begin{equation}
    \label{ThetasGln}
\theta_i 
=
\sum_{j=1}^n
x_j^{{\qqq}^{n-i}}\ot v_j
\end{equation}
for an $\FF$-basis $v_1,\ldots, v_n$ of $V$ and dual $\FF$-basis $x_1, \ldots, x_n$ of $V^*$.
The determinant of the coefficient matrix of these basic derivations 
(with respect to the $v_i$)
is
$\det\coef(\theta_1, \ldots, \theta_n)\doteq Q$.

The module of invariant 
differential $1$-forms,
$(S\ot V^*)^G$, is also free over $S^G$
with basis $\om_1, \ldots, \om_n$
dual to $\theta_1, \ldots, \theta_n$ (see \cref{Dual1-Forms})
with
coefficient matrix 
(with respect to the $x_i$) 
$$
\coef(\om_1, \ldots, \om_n)
\doteq
Q^e\ \coef(\theta_1, \ldots, \theta_n)^{-t}
,
$$
where $-t$ indicates the inverse transpose. Here,
$$
\begin{aligned}
m_i^*= \deg \theta_i = {\qqq}^{n-i}
\quad\text{ and }\quad
m_i = \deg \om_i = e\, [n]_{\qqq} - {\qqq}^{n-i}\, .
\end{aligned}
$$
Note that 
if $f_1, \ldots, f_n$ are a set of basic
invariants 
for $G=\GL_n(\FF_\qqq)$, then
$df_1,\ldots, df_n$ generate  $(S\ot \wedge V^*)^G$ under twisted wedging,
and $\deg f_i=m_i+1$ for all $i$
after possibly reindexing,
see~\cite{HartmannShepler}.

\vspace{2ex}

\subsection*{Analog of Coxeter number}
Our Coxeter number 
analog for $G$ is 
$$
h=m_n+1 = e\, [n]_{\qqq}=e\, |\A|\, 
,
$$
and $G$ is a discriminant-duality group as $m_i+m_i^*=h$
for $i=1,\ldots,n$.
(Alternatively, 
we may apply 
\cref{TFAE-Disc-Duality}
as
the transvection root space for
each hyperplane is maximal.) 
For $G=\GL_n(\FF_{\qqq})$,
the analog of the Coxeter number $h={\qqq}^n-1$ agrees
with the highest degree
of a basic invariant polynomial.

\vspace{2ex}

\subsection*{Invariant mixed forms}
A basis of
the invariant mixed forms
is given in 
\cref{particularbasis}:

\vspace{2ex}

\begin{cor}
\label{GLBasis}
For any group $G$ with
$\SL_n(\FF_\qqq)\subsetneq G \subset \GL_n(\FF_\qqq)$,
the $S^G$-module
$(S\ot \wedge V^*\ot \wedge V)^G$
is free with basis 
$$
\big\{\omega^{\curlywedgeup}_I\, \theta^{}_J: 
I,J\subset[n], \{1,2,\ldots,\max(I)\}\not\subset J\big\}
\ \cup\
\big\{\theta_J\, d \theta_E^{(k)}:0\leq k\leq n, J\subset[n], k+|J|\leq n\big\}
\, .
$$
For $G=\SL_n(\FF_\qqq)$,
the $S^G$-module
$(S\ot \wedge V^*\ot \wedge V)^G$
is free 
with basis as above
except with
$1\ot 1\ot \volv$ replacing
$
Q\ot1\ot\volv \doteq \theta_1\wedge\cdots\wedge \theta_n
=\theta_{[n]}\, d\theta_E^{(0)}
$.
\end{cor}

Notice here that for $I\neq \varnothing$,
$$
\deg (\om_I^{\curlywedgeup}\, \theta^{}_J)
=
e\,[n]_{\qqq}-\sum_{i\in I} {\qqq}^{n-i}+\sum_{j\in J}{\qqq}^{n-j}
\quad\text{and}\quad
\deg (\theta_J\, d\theta_E^{(k)})
=
\sum_{j\in J} {\qqq}^{n-j}
\, .
$$

\vspace{2ex}

\begin{remark}
\emph{
We recover some invariant theory 
structures in the literature.
The algebra of invariant differential forms,
$(S\ot \wedge V^*)^G$, is an exterior algebra over $S^G$ under 
the twisted wedging given by $\omega\curlywedge\omega':=Q^{-e}(\omega\wedge\omega')$ 
for $\om$, $\om'$ of
exterior ranks $\geq 1$,
see M\`ui~\cite{Mui1975}, \cite{HartmannShepler},
and \cref{TwistingWedgingDef}.
The algebra of invariant derivation forms, $(S\ot \wedge V)^G$,
is an exterior algebra over $S^G$ except when $G=\SL_n(\FF_{\qqq})$,
see Crabb~\cite{Crabb2005}
and
\cref{DerivationForms}.
    }
\end{remark}

\vspace{1ex}
\subsection*{Hilbert series}
\cref{HilbertSeries}
gives
the
corresponding Hilbert series
for the trigraded space of mixed forms,
$$
\Hilb\big((S\ot \wedge V^*\ot \wedge V)^G,
\philb, \zhilb, \shilb\big)
=
\sum_{i,k,r}
\dim_{\FF}  
\big((S^i\ot \wedge^k V^*\ot \wedge^r V)^G\big)
\ \philb^i\, \zhilb^k\, \shilb^r
\, .
$$
Recall that $\sigma_i$
is the $i$-th elementary symmetric function
with $\sigma_0=1$
and 
$$
E_-(u)=\prod_{j=0}^{n-1}(1+\philb^{-\qqq^j}u)
\qquad\text{ and }\qquad
E_+(u)=\prod_{j=0}^{n-1}(1+\philb^{\qqq^j}u)
\, .
$$

\vspace{1ex}

\begin{cor}
\label{HilbGL}
 If $\SL_n(\FF_{\qqq})\subsetneq G \subset \GL_n(\FF_{\qqq})$, then
$\Hilb\big((S\ot\wedge V^*\ot\wedge V)^G,\philb,\zhilb,\shilb\big)$
is
\vspace{1ex}
$$
\begin{aligned}
& 
\frac{
\Big(\philb^{e\ts [n]_{\qqq}}
\prod_{i=1}^n(1+\philb^{-{\qqq}^{n-i}}\,\zhilb)
+
\tfrac{1-\philb^{e\ts [n]_{\qqq}}}{1- \zhilb\, \shilb}
\Big)\prod_{i=1}^n
(1+ \philb^{{\qqq}^{n-i}}\, \shilb)
-
\tfrac{(\zhilb\, \shilb)^{n+1}
\, (1-\philb^{e\ts [n]_{\qqq}})}{1- \zhilb\, \shilb}
\prod_{i=1}^n
(1 + \philb^{{\qqq}^{n-i}}\zhilb^{-1})
\rule[-1.5ex]{0ex}{1ex}
}
{\rule{0ex}{2.5ex}
(1-\philb^{e\ts [n]_{\qqq}})
\prod_{i=1}^{n-1}(1-\philb^{{\qqq}^n-{\qqq}^i})
}
\ ,
\end{aligned}
$$
\vspace{1ex}
i.e.,
$$
\begin{aligned}
\rule{0ex}{0ex}
\frac{
\philb^h \, E_-(\zhilb)\, E_+(\shilb)
+(1-\philb^h)
\sum_{i=0}^{n}
\, \sigma_i\, \shilb^i\,
\sum_{j=0}^{n-i}\
(\zhilb\, \shilb)^j
}{
\rule{0ex}{2ex}
(1-\philb^h)
\prod_{j=1}^{n-1}
(1-\philb^{\qqq^n-\qqq^j})
}
\, 
\end{aligned}
$$

\vspace{1.5ex}

\noindent where $h=e[n]_{\qqq}$
and
$
\sigma_i=
\sigma_i(\philb,\philb^\qqq,\ldots,
\philb^{\qqq^{n-1}}).
$

\vspace{2ex}

\noindent If $G=\SL_n(\FF_{\qqq})$, 
then
 $\Hilb((S\ot \wedge V^*\ot \wedge V)^G,
\philb, \zhilb, \shilb)$
is as above, but with
$(1-\philb^{h})\, \shilb^n$
added to the numerator
(with $e=1$).
\end{cor}

Recall that for $G=\GL_n(\FF_{\qqq})$,
$e\, [n]_{\qqq}={\qqq}^n-1$. 
For $G=\SL_n(\FF_\qqq)$, 
the correction term
in the numerator follows from
\cref{HilbertSeries}.
This accounts for the fact that 
$1\ot 1\ot \volv$
lies in an $S^G$-basis of $(S\ot\wedge^0V^*\ot \wedge^n V)^G$ when all the reflections in $G$ are nondiagonalizable,
and not $\theta_1\wedge\cdots\wedge\theta_n$, 
see \cref{GLBasis}.

\vspace{2ex}

\subsection*{Superspace coinvariant algebra}
Rhoades and Wilson \cite{RhoadesWilson2026} recently determined
the bigraded Hilbert series of the superspace coinvariant algebra
$$
\Omega/(\Omega_+^G),
\qquad
\Omega=S\otimes\wedge V^*,
$$
for each group
$\SL_n(\FF_\qqq)\subset G
\subset\GL_n(\FF_\qqq)$.
The proof relies on the twisted exterior-algebra structure of invariant differential forms established in~\cite{HartmannShepler}, which underlies our construction of invariant mixed forms.
In terms of our Coxeter number analog $h$ and coexponents $m_j^*$, 
Theorem~6.3 of~\cite{RhoadesWilson2026} 
takes the form
$$
\Hilb\big(\Omega/(\Omega_+^G),\philb,\zhilb\big)
=
\prod_{i=1}^{n-1}\ [\qqq^n-\qqq^i]_{\philb}
\
\sum_{J\subset[n]}
\zhilb^{|J|}
\
\Big[h-\sum_{j\in J}m_j^*\Big]_{\philb}.
$$
In particular, the terms indexed by singleton subsets involve
$[h-m_j^*]_{\philb}=[m_j]_{\philb}$, reflecting the
exponent--coexponent duality considered here.

There is also a connection between the operators used in the two theories. The contraction operators 
introduced 
in~\cite[Equations~5.12, 5.13]{RhoadesWilson2026}, 
which are adjoint to the modular higher Euler operators, 
are precisely contractions by the basic derivations:
$d_i^{\, (q)} = \iota_{\theta_{n-i}}$
for $0 \leq i \leq n-1$,
see \cref{ThetasGln}
and~\cite[Theorem~6.4]
{RhoadesWilson2026}.
Thus the basic invariant derivations underlying our constructions also play a role in the inverse-system theory of Rhoades and Wilson.

\vspace{1.5ex}

\subsection*{Hilbert Catalan and Kirkman-type series}
We note the Hilbert $\philb$-Catalan-type series 
and $\philb$-Kirkman-type series 
(see \cref{KirkmanDef})
from \cref{CatalanNumber}
for $h=e\, [n]_\qqq$
and elementary symmetric functions
$
\sigma_i=
\sigma_i(\philb,\philb^\qqq,\ldots,
\philb^{\qqq^{n-1}})
$:
$$
\Cat(G,\philb)
\ =\ 
\frac{
1+\philb^h\,
\prod_{j=1}^{n-1}\,
(1-\philb^{h-\qqq^j+1})
}{
\ \ 
\rule{0ex}{2.5ex}
\quad \ \prod_{j=1}^{n-1}\,
(1-\philb^{\qqq^n-\qqq^j})
}
\, 
$$
and, for $0\leq r\leq n$,
$$
\begin{aligned}
\Kirk(G,r,\philb)
\ =\
\ \sigma_r 
\, \Cat(G,\philb)\,
+\frac{\ 
\rule[-1ex]{0ex}{2.5ex}
\sum_{i=1}^{r}
(-\philb^{h+1})^i\, \sigma_{r-i} }
{\rule{0ex}{2.5ex}
\prod_{j=1}^{n-1}
(1-\philb^{\qqq^n-\qqq^j})}
\, 
\end{aligned}
$$
unless $G=\SL_n(\FF_\qqq)$
and $r=n$, in which case 
$$
\Kirk\big(\SL_n(\FF_\qqq),n,\philb\big)
\ =\ 
\Cat(\SL_n(\FF_\qqq),\philb)
\ =\
\frac{
\rule[-1ex]{0ex}{3ex}
1+\philb^h
\prod_{j=1}^{n-1}
(1-\philb^{h-\qqq^j+1})
}{
\qquad
\prod_{j=1}^{n-1}
(1-\philb^{\qqq^n-\qqq^j})
}
\, .
$$

\vspace{1ex}

\subsection*{Full general linear group}
For $G=\GL_n(\FF_\qqq)$,
the Coxeter number analog is
$$h=\qqq^n-1=\deg f_n=\deg \delta
\, ,
$$
for homogeneous basic invariants $f_1, \ldots, f_n$
of nondecreasing degrees
and 
discriminant polynomial $\delta$ in $S^G$ 
(see \cref{DiscriminantPolynomial}),
so
$$
\Cat(G,\philb)
=
\philb^h+(1-\philb^h)\Hilb(S^G,\philb)
=
\Hilb\big(S^G/(\delta),\philb\big)+\philb^h
\, ,
$$
indicating the
Hilbert series of the discriminant hypersurface in the quotient $V/G$.
For
$S^G_+$ the ideal of $S^G$
of invariant polynomials with zero constant term,
$$
\Cat(G, \philb) = \Hilb(S^G / \delta\, S^G_+,\philb)
\, .
$$

\vspace{1ex}

\subsection*{Lewis, Reiner, and Stanton conjecture}
In the nonmodular setting over $\mathbb{R}$ or $\CC$, the $\philb$-Catalan polynomial of an irreducible Coxeter or well-generated complex reflection group $W$ can be realized both as a specialization of the Hilbert series of invariant differential forms 
(see~\cite{Solomon}) 
and as the Hilbert series of 
$(S/J)^W$
for a suitable ideal $J\subset S$  generated by a  homogeneous system of parameters 
spanning a copy of $V^*$ as a $W$-module in degree \(h+1\) 
(see~\cite{BerestEtingofGinzburg2003}, \cite{Gordon2003},
and~\cite{GordonGriffeth2012}).

To extend these ideas to 
$G=\GL_n(\FF_q)$, 
Lewis, Reiner, and Stanton~\cite{LewisReinerStanton2017}
suggested natural candidates
for the hsops to consider, for example,
taking the ideal
$$
J=(x_1^{h+1}, \ldots, x_n^{h+1})
\qquad\text{ for }
h=q^n-1
\, .
$$
Lewis, Reiner, and Stanton conjecture
a closed formula $C_{n,n}(\philb)$
for the
Hilbert series $\Hilb( (S/J)^G, \philb)$
of the invariants in the {\em graded parking space}
$
S/J
$,
suggesting an appropriate analog of the $\philb$-Catalan polynomial for
$\GL_n(\FF_{\qqq})$.
For recent progress, see Ha, Hai, and Nghia~\cite{HaHaiNghia2025}
and Phuc~\cite{Phuc2025}, as well as~\cite{DresherShepler2020}
for the local setting.
Our Hilbert $\philb$-Catalan-type
series is congruent modulo $\philb^{h+1}$ 
to this suggested $\philb$-Catalan polynomial:
$$
\Cat(G,\philb)
\ \equiv\
\Hilb((S/J)^G, \philb)
\ \equiv\
C_{n,n}(\philb)
\ \equiv\
\Hilb(S^G, \philb)
\quad\text{ mod } 
\philb^{h+1}
\, 
$$
(use \cite[Proposition~2.1]{LewisReinerStanton2017}).

This is to be expected since our $\Cat(G, \philb)$ is the graded Euler characteristic of the $G$-invariant part  ${\mathcal{K}}_{\bullet}^G$
of the Koszul complex ${\mathcal{K}}_{\bullet}$
resolving $S/J$.
In characteristic $0$, with $W$ an irreducible Coxeter or well-generated complex
reflection group, taking invariants gives an exact functor, so the graded Euler characteristic is $\Hilb((S/J)^W, \philb)$ and we obtain the classical $\philb$-Catalan polynomial.
In the modular case, taking invariants does not give an exact functor, and the graded Euler characteristic need
not agree with the Hilbert series of \((S/J)^G\).
Nevertheless,
 $\Cat(G,\philb)$ matches the Hilbert series
of the $G$-invariants in 
the graded parking space through degree $h$,
since the generators of $J$ all have degree
 $h+1$.
See~\cite[Section~7.4]{LewisReinerStanton2017}.


\end{document}